\documentclass[a4paper,11pt]{amsart}
\usepackage[T1]{fontenc}
\usepackage[utf8]{inputenc}
\usepackage{amsmath,amssymb,amsthm,mathtools}
\usepackage{enumerate}
\usepackage[margin=1in]{geometry}
\usepackage{hyperref}

\newcommand{\F}{\mathbb F}

\newcommand{\Height}{h}
\newcommand{\Bound}{\operatorname{Bound}}
\newcommand{\Pow}{\operatorname{Pow}}

\newcommand{\Lring}{\mathfrak{L}_{\rm ring}}
\newcommand{\Lp}{\mathfrak{L}_{p}}

\newtheorem{theorem}{Theorem}[section]
\newtheorem{proposition}[theorem]{Proposition}
\newtheorem{lemma}[theorem]{Lemma}
\newtheorem{corollary}[theorem]{Corollary}
\theoremstyle{definition}
\newtheorem{definition}[theorem]{Definition}
\newtheorem{remark}[theorem]{Remark}
\numberwithin{equation}{section}

\begin{document}

\title{Existential definability in $\mathbb{F}_p(t)$}
\author{Arno Fehm}
\address{Technische Universit\"at Dresden, Fakult\"at Mathematik, Institut f\"ur Algebra, 01062 Dresden, Germany}
\email{arno.fehm@tu-dresden.de}
\date{}
\begin{abstract}
Assuming the results of the companion paper \cite{FptB},
for each prime $p$,
we give an existential
formula in the language of rings uniformly defining $\mathbb{F}_q[u]$ in $\mathbb{F}_q(t)$ for $u\in\mathbb{F}_q(t)$,
for all $q=p^\nu$,
and deduce
that the existential theory of $\mathbb{F}_q(t)$ in the language of rings is undecidable. 
We also 
characterize both the sets existentially definable with parameters, and the sets existentially definable without parameters.
As a consequence of the uniformity we obtain that $\overline{\mathbb{F}}_p[t]$ is existentially definable in $\overline{\mathbb{F}}_p(t)$ with parameter $t$,
so that the existential theory of $\overline{\mathbb{F}}_p(t)$ in the language with $t$
is undecidable.
\end{abstract}
\maketitle

\section{Introduction}\label{intro:section}

\noindent Recent AI assisted breakthroughs have established that $\mathbb{Z}$ is diophantine in $\mathbb{Q}$ \cite{OpenAI,Glazer,Burungale,KPV},
so in particular the existential theory ${\rm Th}_\exists(\mathbb{Q})$ of $\mathbb{Q}$ in the language $\mathfrak{L}_{\rm ring}=\{+,-,\cdot,0,1\}$ of rings is undecidable (``Hilbert's tenth problem for $\mathbb{Q}$ is unsolvable'', cf.~\cite{OpenAI}), and the existentially definable sets in $\mathbb{Q}$ are precisely the computably enumerable ones (``$\mathbb{Q}$ has the DPRM property'').

For the function field analogue of $\mathbb{Q}$, the field $\mathbb{F}_q(t)$ where $q=p^e$, Pheidas \cite{Pheidas} and Videla \cite{Videla} had established that the existential theory of $\mathbb{F}_q(t)$ in the language $\mathfrak{L}_{\rm ring}(t)=\mathfrak{L}_{\rm ring}\cup\{t\}$ of rings with parameter $t$ is undecidable,
but they did this {\em not} by proving that $\mathbb{F}_q[t]$ is diophantine in $\mathbb{F}_q(t)$,
so that the DPRM property (in an appropriate formulation) remained an open problem.
Moreover, even an existential definition of $\mathbb{F}_q[t]$ in $\mathbb{F}_q(t)$ with parameters would not immediately imply the undecidability of the existential $\mathfrak{L}_{\rm ring}$-theory ${\rm Th}_\exists(\mathbb{F}_q(t))$, so also this problem remained open.

Together with its AI generated -- but in the case $p=3$ also Lean verified -- companion paper \cite{FptB},
this note uses ideas in particular from \cite{KPV} to prove the following uniform existential definability, which resolves all of these problems at the same time:

\begin{theorem}\label{intro:main}\label{thm:main}
For every prime $p$, there is an existential $\mathfrak{L}_{\rm ring}$-formula $\phi_p(x,u)$ such that, for every $q=p^\nu$ and all $x,u\in\mathbb{F}_q(t)$, one has
$\mathbb{F}_q(t)\models\phi_p(x,u)$ if and only if $x\in\mathbb{F}_q[u]$.
\end{theorem}

It follows immediately that 
$\mathbb{F}_q[t]$ is existentially definable in $\mathbb{F}_q(t)$
with parameter $t$, 
in particular diophantine in $\mathbb{F}_q(t)$,
which answers
\cite[Question~4.4]{CZ}.
First-order definitions of $\mathbb{F}_q[t]$ in $\mathbb{F}_q(t)$ with parameter $t$
were given in \cite{Ershov,Penzin},
and see e.g.~\cite{ShlPoly, EM}
for such definitions with restrictions on quantifier complexity;
uniform first-order definability of $\mathbb{F}_q[u]$ in $\mathbb{F}_q(t)$ is treated in \cite{Rumely}.
It also follows immediately that $\mathbb{F}_q(u)$ is uniformly existentially definable in $\mathbb{F}_q(t)$,
which answers a question by Pasten
\cite[Open Problems, Question~11]{OWR}.
Another consequence is the undecidability of the existential theory ${\rm Th}_\exists$ in the language of rings:

\begin{corollary}\label{cor:intro_undec}
For every $q$, no algorithm decides, given a polynomial $f$ over $\mathbb F_p$ in finitely
many variables, whether $f$ has a zero in $\mathbb{F}_q(t)$. 
In particular, ${\rm Th}_\exists(\mathbb{F}_q(t))$ is undecidable.
\end{corollary}

This answers the question recorded for example in 
\cite[Open Problems, Question~8, p.~2860]{OWR},
\cite[p.~71]{Tyrrell},
\cite[Question~1.1]{DaansFrob}.
The undecidability of the full first-order theory 
goes back to
\cite{Ershov,Penzin},
where it is deduced from the corresponding results on first-order definability,
the undecidability of the existential theory with parameter $t$ is due to Pheidas and Videla, as mentioned above,
and \cite[Corollary 5.9]{AF26} deduced the undecidability of the $\forall_1\exists$-$\Lring$-theory.

As for the DPRM property, it is clear that not all computably enumerable sets in $\mathbb{F}_q(t)$ can be existentially $\Lring$-definable.
For example, $\mathbb{F}_q[t]$ is not even first-order definable in $\mathbb{F}_q(t)$ in $\Lring$ (without parameters), as it is not preserved by automorphisms.
However, we do get the following two variants, which 
characterize sets that are existentially definable with or without parameters:
  
\begin{corollary}\label{cor:dprm}\label{cor:embedding}
Write $\mathbb{F}_q=\mathbb{F}_p(\alpha)$.
A subset $X\subseteq \mathbb{F}_q(t)^n$ is
\begin{enumerate}[(a)]\setlength{\itemsep}{0pt}
\setlength{\parskip}{0pt}\vspace{-0.1cm}
\item\label{cor:DPRMa} existentially $\mathfrak{L}_{\rm ring}(t,\alpha)$-definable 
if and only if it is computably enumerable, and
\item\label{cor:DPRMb} existentially $\mathfrak{L}_{\rm ring}$-definable if and only if it is computably enumerable and $\sigma(X)\subseteq X$ for every 
$\sigma\in{\rm End}(\mathbb{F}_q(t))$.
\end{enumerate}
\end{corollary}

In fact, similar to $\mathbb{Z}$ and $\mathbb{Q}$,
the existence of a universal diophantine set in $\mathbb{F}_q[t]$ gives an upper bound on the existential rank of $\mathbb{F}_q(t)$ in the sense of \cite{DDF}:

\begin{corollary}\label{cor:rank} 
For every $q$,
there is a constant $N_q$ such that  for every $n$,
every
$X\subseteq\mathbb{F}_q(t)^n$
which is existentially definable with parameters
is also definable with parameters by an existential formula in prenex form with at most $N_q$ quantifiers. 
\end{corollary}

The uniformity in the finite constant field has strong consequences for infinite extensions:

\begin{corollary}\label{thm:main2}
For every algebraic extension $L/\F_p$ and all $x,u\in L(t)$,
one has $L(t)\models\phi_p(x,u)$
if and only if $x\in L[u]$.
In particular, $\overline{\F}_p[t]$ is diophantine in $\overline{\F}_p(t)$.
\end{corollary}

This gives some answer to the question posed at the end of the introduction in \cite{PV},
in the special case of rational function fields.

\begin{corollary}\label{intro:arbitrary-constants}\label{cor:arbitrary-undec}
The existential $\Lring(t)$-theory of $F(t)$ is undecidable for
every field $F$ of positive characteristic.
\end{corollary}

While this was known for $F$ that do not contain algebraically closed subfields, cf.~\cite{KimRoush,EisShl}, \cite[Theorem~1.4]{DaansFrob},
for algebraically closed $F$, in particular for $F=\overline{\F}_p$,
it was a longstanding question,
see \cite{PheidasExtensions}, \cite{PheidasZahidi},
\cite[Question~1.6]{DaansFrob}. 

We give the short deductions of Corollaries~\ref{cor:intro_undec}--\ref{cor:arbitrary-undec} from Theorem \ref{thm:main}
in Section \ref{sec:cor}.
The rest of this manuscript
and the companion paper \cite{FptB}
are then devoted to proving Theorem \ref{thm:main}, which is done in two largely separate steps.
First, Section~\ref{sec:proof_of_thm} of this paper
proves Theorem~\ref{thm:main}
assuming
the existence of a
binary existential predicate $\Phi_u(b)$
(which following \cite{KPV} we denote with $\Phi$ in honour of Pheidas)
and a prime $\ell<p$ for odd $p$, or $\ell=3$ for $p=2$, such that for every finite extension $\mathbb{F}_q/\mathbb{F}_p$, all $u,b\in\mathbb{F}_q(t)$,
\begin{enumerate}[(i)]
\setlength{\itemsep}{0pt}\setlength{\parskip}{0pt}\vspace{-0.1cm}
\item\label{Phi1} if $\Phi_u(b)$ holds and $b$ has a pole at a place where $u$ is regular, then $\ell$ divides its order, and  
\item\label{Phi2} if $u\notin\mathbb{F}_q$ and $b\in\mathbb{F}_p[u]$, then $\Phi_u(b)$ holds.
\end{enumerate}
The existence of $\Phi_u(b)$ 
is then proven in
\cite{FptB} 
in five different cases according to the
residue class of $p$ mod 12.
We conclude this introduction with a slightly more detailed overview of the proof and its origin:

As stated above, Section~\ref{sec:proof_of_thm} deduces Theorem \ref{thm:main}
assuming a $\Phi_u(b)$ with \eqref{Phi1} and \eqref{Phi2}.
Key ingredients here are 
modern results on two concepts introduced already by Denef in \cite{Denef}:
the uniform existential definability of Frobenius orbits  \cite{PastenOrbits,DaansFrob},
as well as positive existential definability of multiplication in $\mathbb{N}$ from addition and the relation $|_p$  \cite{PPV}.
Corollary~\ref{cor:intro_undec}
is obtained already 
in Section~\ref{arith:section},
and
Section~\ref{pack:section}
provides a uniform definition of $\mathbb{F}_p[u]$ in $\mathbb{F}_q(t)$.
The final step in Section~\ref{sec:coefficients} uses Artin--Schreier classes to pass from $\mathbb F_p[u]$ to $\mathbb F_q[u]$,
uniformly in~$q$.
Conditions \eqref{Phi1} and \eqref{Phi2}
are a slight adaptation and generalization of
Pheidas's even-order pole
predicate \cite[Lemma~4.8]{PheidasPoles} in the form used by
Kozachinskiy, Pasten and Vidaux \cite[Lemma~4.1]{KPV}.
They use the abc conjecture, their hypothesis (Y), to bound heights,
and Dickson's conjecture, their hypothesis (Z), to represent each integer
as a sum with prescribed conditions on the prime factors \cite[Lemmas~5.2 and~6.1]{KPV}.
Here Lemma~\ref{pre:simple} supplies the height estimate by counting simple points in fibres, and Proposition~\ref{arith:translation} reads integers from orders at such points. 

The companion paper \cite{FptB} then constructs
$\Phi_u(b)$ satisfying \eqref{Phi1} and \eqref{Phi2}, again following classical ideas.
In \cite{KPV}, the analogous step
uses their hypothesis (X), finiteness of the relevant Tate--Shafarevich groups,
which in the function field setting holds unconditionally when the Jacobians are isotrivial,
as follows from Milne's thesis \cite{Milne_thesis,MilneConstant}.
The construction in \cite{FptB} uses curves of genus one
for \(p=3\) and
odd \(p\equiv2\pmod3\),
curves of higher genus for
\(p\equiv7\pmod{12}\),
and a pair of cyclic covers of odd prime degree for $p\equiv1\pmod{12}$.
For $p=2$, it uses three plane cubics
and a common cubic twist.

\subsection{Consequences of Theorem \ref{thm:main}}
\label{sec:cor}

If not stated otherwise, all definabilities are in $\mathbb{F}_q(t)$, where $q$ is fixed.
By Theorem~\ref{thm:main}, $\phi_p(x,t)$ is an existential $\mathfrak{L}_{\rm ring}(t)$-formula defining $\mathbb{F}_q[t]$,
and
$$
 \psi_p(x,u):\Leftrightarrow \exists y(y\neq0\wedge\phi_p(y,u)\wedge\phi_p(xy,u))
$$
is an existential $\mathfrak{L}_{\rm ring}$-formula defining $\mathbb{F}_q(u)$ for every $u$.

To deduce Corollary \ref{cor:intro_undec},
note that one obtains a many-one reduction from the existential
$\mathfrak{L}_{\rm ring}(t)$-theory of $\mathbb{F}_q[t]$,
which is undecidable by \cite{Denef},
to ${\rm Th}_\exists(\mathbb{F}_q(t))$:
Write a given existential $\mathfrak{L}_{\rm ring}(t)$-sentence $\psi$
as $\exists z_1,\dots,z_r\eta(\mathbf{z},t)$ where $\eta(\mathbf{z},u)$ is a quantifier-free $\mathfrak{L}_{\rm ring}$-formula; then

$$
 \mathbb{F}_q[t]\models\psi 
  \quad\Leftrightarrow\quad 
 \mathbb{F}_q(t)\models \exists u,z_1,\dots,z_r\Big(u^q\neq u\wedge\bigwedge_{i=1}^r\phi_p(z_i,u)\wedge\eta(\mathbf{z},u)\Big),
$$
as $\mathbb{F}_q[t]\rightarrow\mathbb{F}_q[u]$, $f\mapsto f(u)$, is an isomorphism sending $t$ to $u$, as long as $u\notin\mathbb{F}_q$.
The reduction from existential $\mathfrak{L}_{\rm ring}$-sentences to zeros of polynomials over $\mathbb F_p$ is then standard, see e.g.\ \cite[Remark~3.4]{DDF}.

To deduce Corollary \ref{cor:dprm},
first note that 
$\mathbb{F}_q(t)$ is uniquely listable in the sense of 
Pasten, see \cite[Corollary 3.34]{PastenDPRM},
so the answer to the question which sets are computably enumerable is independent of which standard enumeration of $\mathbb{F}_q(t)$ we choose.
Then \eqref{cor:DPRMa} follows from the facts that $\mathbb{F}_q[t]$ is diophantine in $\mathbb{F}_q(t)$,
and that $\mathbb{F}_q[t]$ has the DPRM property in this language by \cite{DemeyerDPRM}, cf.~\cite[Proposition~4.14]{PastenDPRM}.
For \eqref{cor:DPRMb}, obviously all existentially $\mathfrak{L}_{\rm ring}$-definable sets $X\subseteq\mathbb{F}_q(t)^n$ are computably enumerable and preserved by every $\sigma\in{\rm End}(\mathbb{F}_q(t))$.
For the converse, by \eqref{cor:DPRMa} there exists an existential $\mathfrak{L}_{\rm ring}$-formula with parameters from $\mathbb{F}_q(t)$ that defines $X$; as $\mathbb{F}_q(t)$ is generated by $t$ and $\alpha$, we can rewrite this formula as
$\exists\mathbf{z}\psi(\mathbf{x},\mathbf{z},t,\alpha)$, where $\psi(\mathbf{x},\mathbf{z},u,a)$ is a quantifier-free $\mathfrak{L}_{\rm ring}$-formula.
Then $X$ is defined by
$$
  \exists \mathbf{z},u,a\Big(u^q\neq u\wedge f(a)=0\wedge{\bigwedge_{j=1}^n\psi_p(x_j,u)\wedge}\bigwedge_{i=1}^r\psi_p(z_i,u) \wedge\psi(\mathbf{x},\mathbf{z},u,a)\Big),
$$
where $f$ is the minimal polynomial of $\alpha$ over $\mathbb{F}_p$, and
$\psi_p$ is the formula uniformly defining $\mathbb{F}_q(u)$ from above.
Indeed, for $\xi\in X$ choose witnesses $u=t$, $a=\alpha$;
conversely, if $u^q\neq u$, $f(a)=0$, $\xi\in\mathbb F_q(u)^n$, $\zeta\in\mathbb{F}_q(u)^r$ 
are such that $\psi(\xi,\zeta,u,a)$ holds,
then there is a unique $\sigma\in{\rm End}(\mathbb{F}_q(t))$ with $\sigma(t)=u$ and $\sigma(\alpha)=a$,
and applying $\sigma^{-1}$ gives that
$\mathbb{F}_q(t)\models\exists\mathbf{z}\psi(\sigma^{-1}(\xi),\mathbf{z},t,\alpha)$,
hence $\sigma^{-1}(\xi)\in X$,
and so the assumption $\sigma(X)\subseteq X$ implies that
$\xi\in X$.

Corollary \ref{cor:rank} follows immediately 
from the fact that
$\mathbb{F}_q[t]$ is diophantine in $\mathbb{F}_q(t)$.
This is written out in \cite[Corollary 8.24]{DDF} for $q=p$, 
but the proof goes through for general $q$,
as the main ingredient, \cite{DemeyerDPRM} proves the DPRM property
not just for $\mathbb{F}_p[t]$ but for $\mathbb{F}_q[t]$.
See also \cite[Proposition 5.23]{PastenDPRM}.

Corollary~\ref{thm:main2} for algebraic extensions $L$ of $\mathbb{F}_p$ follows immediately from Theorem \ref{thm:main}, as $L(t)$ and $L[u]$ are the direct limits of $\mathbb{F}_q(t)$ and $\mathbb{F}_q[u]$, respectively,
where $\mathbb{F}_q$ runs over the finite subfields of $L$ with $u\in\mathbb{F}_q(t)$,
and $\phi_p$ is existential.

Finally, we deduce Corollary~\ref{cor:arbitrary-undec}.
By \cite[Theorem~1.1(2)]{PPV}, 
there is a uniform positive-existential $\Lring(t)$-interpretation of $(\mathbb{N},+,\cdot,0,1)$ in the class of all $F[t]$, for $F$ a field of positive characteristic.
In particular, there is a map 
$\varphi\mapsto\varphi'$ 
from positive existential $\{+,\cdot,0,1\}$-sentences to positive existential $\Lring(t)$-sentences such that 
$\mathbb{N}\models\varphi$ if and only if
$F[t]\models\varphi'$, for any or all $F$.
The relativization $\varphi^{p}$ of $\varphi'$ to $\phi_p(x,t)$ is then an existential $\Lring(t)$-sentence,
and $\mathbb{N}\models\varphi$ if and only if 
$L(t)\models\varphi^{p}$ for any or all algebraic extensions $L$ of $\mathbb{F}_p$,
and this implies the same statement for all extensions $L$ of $\mathbb{F}_p$.
Indeed, if $\mathbb{N}\models\varphi$, then $\mathbb{F}_p(t)\models\varphi^{p}$ and thus $L(t)\models\varphi^{p}$; 
conversely, if $L(t)\models\varphi^{p}$,
then $\overline{L}(t)\models\varphi^{p}$,
and since $\overline{\mathbb{F}}_p(t)$ is existentially closed in $\overline{L}(t)$ by Tarski's theorem and \cite[Lemma 7.2]{DDF},
and $\overline{\mathbb{F}}_p(t)=\varinjlim_{q}\mathbb{F}_q(t)$,
we get that $\mathbb{F}_q(t)\models\varphi^{p}$
for some $q=p^\nu$,
and thus $\mathbb{N}\models\varphi$.
As the positive existential theory of $\mathbb{N}$ is undecidable by the
Davis--Putnam--Robinson--Matiyasevich theorem \cite[\S5.7]{DPRM},
it follows that the existential $\Lring(t)$-theory of $L(t)$ is undecidable, for any field $L$ of characteristic $p$.

\subsection{Notation and preliminaries}\label{sec:notation}

We work with $\mathbb N:=\{0,1,2,\ldots\}$.
For the rest of this document,
fix a prime $p$ and write $k:=\mathbb{F}_p$ and $K_0:=\mathbb{F}_p(t)$.
Fix once and for all a power $Q=p^s\ge25$,
and let $g_Q:=T^Q-T\in k[T]$.
Let $\varepsilon:=1$ for $p$ odd, and $\varepsilon:=2$ for $p=2$.
We also use the notation $q=p^e$, $\kappa:=\mathbb{F}_q$, $K:=\mathbb{F}_q(t)$,
where typically $e$ will {\em not} be fixed.

\begin{definition}
For  \(f\in K\setminus\kappa\),
write \(f=f_0^{p^d}\) with \(d\)
maximal. 
We call \(\delta(f):=d\) the {\bf depth} of~\(f\).
The rational map
\(f_0:\mathbb P^1\to\mathbb P^1\) is separable, and
we call
$$
 h(f) := [K:\kappa(f)] = {\rm deg}(f)_\infty = p^d{\rm deg}(f_0)
$$
the {\bf height} of $f$.
For $f\in\kappa$ we set $\delta(f):=\infty$ and $h(f):=0$.
\end{definition}
We will use the following easy and well-known properties of depth and height:
\begin{itemize}\setlength{\itemsep}{0pt}
\setlength{\parskip}{0pt}
\item $\delta(x+y),\delta(xy)\geq\min\{\delta(x),\delta(y)\}$ for all $x,y\in K^\times$, with equality 
if $\delta(x)\neq\delta(y)$
\item $h(x+y),h(xy)\leq h(x)+h(y)$, $h(x^r)=rh(x)$ for all $x,y\in K$, $r\in\mathbb{N}$
\end{itemize}
By a geometric point we always mean
some $\xi\in\mathbb{P}^1(\overline{\kappa})$, 
and we denote by $v_\xi$ the corresponding normalized discrete valuation.

We call any binary relation $\Phi$ on $K$ 
that satisfies \eqref{Phi1} and \eqref{Phi2} for some prime $\ell<p$ if $p$ is odd and $\ell=3$ if $p=2$, a {\bf pole predicate},
or an {\bf $\ell$-pole predicate}.
Once some predicate $R$ is shown or assumed to be definable, we abuse notation and use $R$ in formulas, to be replaced by that fixed formula defining $R$.

When writing down existential $\Lring$-formulas we will freely use fractions, as they can be eliminated by introducing additional existential quantifiers.
A formula that will appear both in Section~\ref{sec:proof_of_thm} and in \cite{FptB}
without further reference
is 
the $\Lring$-formula
$\varphi_0(a,b)$, which is
$\phi_{\mathfrak{g}}(a,b)$ from \cite[Lemma~4.2]{DaansFrob} for $\mathfrak{g}=0$,
which for $a,b\in K$ satisfies
\begin{itemize}\setlength{\itemsep}{0pt}
\setlength{\parskip}{0pt}
    \item if $(a,b)\notin\kappa^2$,
    then $K\models\varphi_0(a,b)$ if and only if $b\in a^{p^\mathbb{Z}}$, and
   \item if $(a,b)\in\kappa^2$
   and either $b\in a^{p^\mathbb{N}}$ or $a\in b^{p^\mathbb{N}}$, then $K\models\varphi_0(a,b)$.
\end{itemize}

\pdfbookmark[0]{AI disclosure}{ai-disclosure}
\subsection*{AI disclosure}
This project started out from a purely AI generated file.
On 19 and 20 November 2026, OpenAI's GPT-6.2 Astra was used to adapt
the argument of \cite{KPV},
which itself was motivated by
OpenAI's 6 October 2026 preprint on the undecidability of the existential
theory of $\mathbb Q$ 
\cite{OpenAI},
to obtain a proof of Theorem \ref{thm:main} for fixed odd $q$
conditional on finiteness of the relevant Tate--Shafarevich groups.
Astra was then used to eliminate this finiteness assumption.
Anthropic's Claude Fable 5.2 was used to check the proofs in odd characteristic and supply a proof for $p=2$. 
The uniformity in $q$ was added on 24 and 25 November 2026.
The author then rewrote the parts that appeared in this note, and separated the rest into the companion paper \cite{FptB}.
A Lean (auto-)formalization of this note,
as well as of \cite{FptB} in the case $p=3$, is available on \href{https://github.com/Arno-Fehm/Fpt}{GitHub}.

\subsection*{Acknowledgements}
Upon sending a draft version to Hector Pasten, the author learnt that Pasten and Vidaux were just finishing a paper 
proving existential definability of $\mathbb{F}_q[t]$ in $\mathbb{F}_q(t)$, for $q\equiv 3\mbox{ mod }4$, as well as a generalization to global function fields. 
This was released on 24 November 2026 as \cite{PV}.
A.F.~would like to thank Pasten and Vidaux for sharing their draft, and for the kind exchange.
He would also like to thank Pierre Touchard for helpful discussions, and Sylvy Anscombe, Nicolas Daans and Philip Dittmann for comments on earlier versions.


\section{Proof of Theorem \ref{thm:main} from  an existential pole predicate}\label{sec:proof_of_thm}

\noindent This section constructs the formula $\phi_p$ of Theorem~\ref{thm:main}
from an existentially $\Lring$-definable pole predicate $\Phi$.
The formulas in this construction depend only on $p$, $\ell$ and the formula for $\Phi$.

\subsection{The Frobenius orbit predicate \texorpdfstring{$\mathcal{F}$}{F}}\label{prelim:section}

The goal of this subsection is to give an existential $\Lring(u)$-definition, uniform in nonconstant $u$, of the relation $b= a^{p^s}$ for some $s\in\mathbb{Z}_{\geq0}$.
For $p>2$, an existential $\Lring(t)$-definition is given
by Pasten \cite[Theorem~1.5]{PastenOrbits}, with correction in \cite[Remark~4.4]{DaansFrob},
and Daans \cite[Lemma~4.2]{DaansFrob}
gives an existential $\Lring$-definition of the symmetric version
$a=b^{p^s}$ for some $s\in\mathbb{Z}$,
for all $p$ and assuming $a,b\notin\kappa$.
We use a pole predicate to
break this symmetry.

\begin{lemma}\label{pre:simple}
For a separable rational map \(f\colon\mathbb P^1\to\mathbb P^1\) of degree \(d\),
and a finite set $Y\subseteq\mathbb{P}^1(\overline{k})$,
the number of $x\in\mathbb{P}^1(\overline{k})$
with $f(x)\in Y$ at which $f$ is unramified
is at least
$(|Y|-4)d+4$. \label{height:fibres}
\end{lemma}

\begin{proof}
Let $m=|Y|$.
The Riemann--Hurwitz formula gives $2(d-1)\geq\sum_y\sum_{f(x)=y}(e_{x|y}-1)$, so the number of $x$ at which $f$ is ramified is at most $2(d-1)$.
As $\sum_{f(x)=y} e_{x|y}=d$ for every $y$, 
we get 
that $dm=\sum_{y\in Y}\sum_{f(x)=y}e_{x|y}$,
so as $e_{x|f(x)}\geq 2$
for every ramified $x$,
there are at least
$dm-2\cdot 2(d-1)=(m-4)d+4$
many unramified $x$ lying over a point of $Y$.
\end{proof}

\begin{definition}\label{def:frobenius}
For $a,b\in K$ define the binary relation $\mathcal{F}(a,b)$ to hold if $b\in a^{p^\mathbb{N}}$,
i.e.~$b=a^{p^{j}}$ for some $j\geq 0$.
\end{definition}

\begin{lemma}\label{pre:common-exponent}
Given an existential $\ell$-pole predicate $\Phi$, there is an existential $\Lring$-formula
$D^\Phi(u,u',a,b)$
such that, in each $K$,
for each $u\in K\setminus\kappa$ and all $u',a,b\in K$,
\begin{equation}\label{pre:fixed-witness}
 D^\Phi(u,u',a,b)\quad\Longleftrightarrow\quad
 u'=u^{p^j}\ \text{and}\ b=a^{p^j}\ \text{for some }j\geq0.
\end{equation}
Moreover, for $u\in\kappa$,
if $D^\Phi(u,u',a,b)$ holds then either $a,b\in\kappa$ or $a,b\notin\kappa$.
\end{lemma}

\begin{proof}
Let $\Phi$ be an existentially $\Lring$-definable $\ell$-pole predicate.
Recall the definition of $\varepsilon$,
and note that $\ell-\varepsilon p^j$ is negative and prime to $\ell$
for every $j\ge1$. 
Let $\varphi_0(a,b)$ be the $\Lring$-formula introduced in Section~\ref{sec:notation}.
For $a\notin\kappa$, the formula
\[
 \varphi_1(a,b):=\varphi_0(a,b)\wedge\Phi_a\Big(\frac{g_Q(b)^\ell}{g_Q(a)^\varepsilon}\Big)
\]
holds precisely when $b=a^{p^j}$ for some $j\ge0$. 
Indeed,
if \(b=a^{p^j}\), then 
$$
 z:=\frac{g_{Q}(b)^\ell}{g_{Q}(a)^\varepsilon}=g_{Q}(a)^{\ell p^j-\varepsilon}\in k[a],
$$
 so $\Phi_a(z)$ holds by \eqref{Phi2}.
Conversely,
if $a=b^{p^j}$ with $j>0$, then $z=g_{Q}(b)^{\ell-\varepsilon p^j}$.
Write \(b=b_0^{p^d}\) with $d=\delta(b)$. 
By Lemma~\ref{pre:simple}, the separable map \(b_0\) has an unramified point $x$
over one of the \(Q\geq 4\) distinct elements $y$ of \(\F_Q\). 
Then \(a=b^{p^j}\) is
regular at $x$, and \(g_{Q}(b)=g_{Q}(b_0)^{p^d}\) has a zero at $x$ of order \(p^d\),
as $g_{Q}$ has a simple zero at every $y\in\mathbb{F}_Q$.
Thus $z$ has order $p^d(\ell-\varepsilon p^j)$,
and since this number is negative and prime to $\ell$, \eqref{Phi1} excludes this case.

Then define the $\Lring$-formula
${D^\Phi}(u,u',a,b)$
as
$$
 \varphi_1(u,u')\wedge \varphi_0(a,b)\wedge\varphi_0(ua,u'b)\wedge\varphi_0(u(a+1),u'(b+1)).
$$
Fix $u\notin\kappa$. If $b=a^{p^j}$ for $j\geq0$, then every conjunct is satisfied with $u'=u^{p^j}$.
Conversely, suppose that every conjunct is satisfied.
Then $u'=u^{p^j}$ for some $j\geq0$.
If either $a$ or $b$ is zero, then $\varphi_0(a,b)$ implies that the other one is in $\kappa$, and $\varphi_0(ua,u'b)$  then shows that it is zero since $u,u'\notin\kappa$. 
We may therefore assume $ab\ne0$.
If $a\in\kappa$, then $b\in\kappa$ and $ua\notin\kappa$,
and so $u^{p^j}b=u'b=u^{p^k}a^{p^k}$ for some $k\in\mathbb{Z}$,
which 
by comparing orders at one of the poles or zeros of $u$
immediately implies that $k=j\geq0$ and $b=a^{p^k}$.
If on the other hand $a\notin\kappa$, then
$b=a^{p^k}$ for some $k\in\mathbb{Z}$.
Let $v$ be the valuation corresponding to a zero of $a$,
so $v(a)>0$ and $v(a+1)=0$.
If $v(u)=0$, then $v(ua)>0$, in particular $ua\notin\kappa$
and thus
$u^{p^j}a^{p^k}=u'b=u^{p^l}a^{p^l}$ for some $l\in\mathbb{Z}$,
hence $u^{p^j-p^l}=a^{p^l-p^k}$,
so $0=(p^j-p^l)v(u)=(p^l-p^k)v(a)$, thus $k=l$, and consequently $l=j$.
And if $v(u)\neq 0$, then $v(u(a+1))\neq0$, in particular $u(a+1)\notin\kappa$, and we similarly get that
$u^{p^j-p^l}=(a+1)^{p^l-p^k}$ for some $l$,
thus $(p^j-p^l)v(u)=(p^l-p^k)v(a+1)=0$, hence $l=j$, and thus $k=l$.
In either case we conclude that $k=j\geq0$.
The claim for $u\in\kappa$ follows already
from $\varphi_0(a,b)$.
\end{proof}

\begin{proposition}\label{pre:directed}
Given an existential $\ell$-pole predicate $\Phi$, there is an existential $\Lring$-formula
$\mathcal F_u^\Phi(a,b)$
such that, in each $K$,
$\mathcal F_u^\Phi$ defines $\mathcal{F}$
for each $u\in K\setminus\kappa$.
Moreover, for $u\in\kappa$,
if $\mathcal{F}_u^\Phi(a,b)$ holds then either $a,b\in\kappa$ or $a,b\notin\kappa$.
\end{proposition}

\begin{proof}
With $D^\Phi$ as in Lemma~\ref{pre:common-exponent}, put
$\mathcal F_u^\Phi(a,b):=\exists u'\,D^\Phi(u,u',a,b).$
For $u\notin\kappa$, Lemma~\ref{pre:common-exponent} gives $\mathcal F_u^\Phi(a,b)$ exactly when
$b=a^{p^j}$ for some $j\ge0$, with witness $u'=u^{p^j}$. The claim for $u\in\kappa$ follows from the last assertion in Lemma~\ref{pre:common-exponent}.
\end{proof}

\begin{corollary}\label{const:uniform}
Given an existential $\ell$-pole predicate $\Phi$, there is an existential $\Lring$-formula
$\mathsf C_p(z)$
that defines $\kappa$ in every $K$.
\end{corollary}

\begin{proof}
We can take $\exists u(\mathcal{F}_u^\Phi(z^p,z)\wedge \mathcal{F}_{u+z}^\Phi(z^p,z))$.
Indeed, for 
$z\in\kappa$, 
we have $t,t+z\notin\kappa$ and 
$\mathcal{F}(z^p,z)$ holds as Frobenius has finite order on $\kappa$.
And for $z\in K\setminus\kappa$, $\mathcal{F}(z^p,z)$ fails as $\delta(z^p)>\delta(z)$,
and either $u\notin\kappa$ or $u+z\notin\kappa$ for any $u$.
\end{proof}

\begin{remark}
Proposition \ref{pre:directed} is almost a special case of
\cite[proof of Theorem~4.3]{DaansFrob},
whose ideas it uses,
except that the latter requires that $u\notin K^p$.
Note that for fixed $q$, 
$\exists u(u^q-u\neq 0\wedge \mathcal{F}_u^\Phi(x,y))$ is an existential $\Lring$-definition of $\mathcal{F}$ in $\mathbb{F}_q(t)$, but we will not use this.
\end{remark}

\subsection{The depth bound predicate \(\mathsf{Depth}\)}\label{height:sec}

This subsection and the next introduce two predicates that bound the depth and height of elements with respect to the depth respectively height of $u$.
Recall the definitions of $\varepsilon$
and $Q$.

\begin{definition}
For
an $\ell$-pole predicate $\Phi$
and $x,u\in K$ define
\(\mathsf{Depth}^\Phi(x,u)\)
to hold if $x\in\kappa$, or $u\in\kappa$,
or there exist
\(q_1,r,\Lambda\in{p}^\mathbb{N}\), with
\(q_1\ge Q,\ r\ge p,\ \Lambda\ge1\), and
$\Phi_u(D_1)\wedge\Phi_u(D_2)$
where
$$
 D_0=u^{q_1}-u,\quad D_1=\frac{D_0^{\ell \Lambda}}{x^Q-x},\quad  D_2=\frac{(x^r-x)^\ell}{D_0^\varepsilon}.
$$
\end{definition}

\begin{lemma}\label{lem:depthdef}
If $\Phi$ is existentially $\Lring$-definable in $K$,
then so is
$\mathsf{Depth}^\Phi(x,u)$.
\end{lemma}

\begin{proof}
The existential quantifiers over powers of $p$ can be eliminated using the predicate $\mathcal F_u^\Phi$ from Proposition~\ref{pre:directed}.
Indeed, $\mathsf{Depth}^{\Phi}(x,u)$ is equivalent to
\[
\begin{aligned}
 &\mathsf C_p(x)\vee \mathsf C_p(u)\vee\exists U,W,X\Big(
      \mathcal{F}_u^\Phi(u^Q,U)\wedge \mathcal{F}_u^\Phi(U-u,W)\\
 &\qquad{}\wedge \mathcal{F}_u^\Phi(x^p,X)\wedge
 \Phi_u\Big(\frac{W^{\ell}}{x^Q-x}\Big)\wedge
 \Phi_u\Big(\frac{(X-x)^\ell}{(U-u)^\varepsilon}\Big)\Big).\qedhere
\end{aligned}
\]
\end{proof}

\begin{proposition}\label{height:guard-lemma}
Let $\Phi$ be a pole predicate.
If \(u=u_0^{p^d}\notin\kappa\) has depth \(d\), then
$$
x\in\F_p[u]\ \Longrightarrow\ \mathsf{Depth}^\Phi(x,u)\
 \Longrightarrow\ x\in K^{p^d}. 
$$
\end{proposition}

\begin{proof}
For $x\in\kappa$, both implications are trivial, so let $x\in K\setminus\kappa$.

If $x\in\mathbb{F}_p[u]$, write \(x=P(u)\) with \(P\in\mathbb{F}_p[T]\) nonconstant.
Choose \(q_1\ge Q\) so that all roots of \(P(T)^Q-P(T)\) belong to
\(\F_{q_1}\),
so 
\(P(T)^Q-P(T)\mid(T^{q_1}-T)^{\ell \Lambda}\)
for sufficiently large \(\Lambda\).
In particular, $x^Q-x\mid D_0^{\ell\Lambda}$ in $\mathbb{F}_p[u]$, i.e.~$D_1\in\mathbb{F}_p[u]$.
Similarly,
since \(P\) has
coefficients in \(\F_p\), \(T^{q_1}-T\) divides \(P(T)^{q_1}-P(T)\),
hence
$D_0^\varepsilon\mid (x^r-x)^\ell$ in $\mathbb{F}_{p}[u]$ for \(r=q_1\),
i.e.~$D_2\in\mathbb{F}_p[u]$. 
Then \eqref{Phi2} implies that
$\Phi_u(D_1)$ and $\Phi_u(D_2)$,
thus $\mathsf{Depth}^\Phi(x,u)$ holds.

Next, if $\mathsf{Depth}^\Phi(x,u)$ holds,
write \(x=x_0^{p^b}\) with \(b\) maximal,
and suppose $x\notin K^{p^d}$, i.e.~\(d>b\).
Let $S_1$ be the set of $\xi\in\mathbb{P}^1(\bar{k})$ with $x_0(\xi)\in\F_Q$ at which $x_0$ is unramified.
At $\xi\in S_{1}$,
the order of \(x^Q-x\) is precisely
\(p^b\), which is prime to $\ell$. 
If $u$ is regular at such $\xi$
and $u(\xi)\notin\F_{q_1}$, 
then \(D_0=u^{q_1}-u\) has order $0$ at $\xi$. 
Since we assumed $\Phi_u(D_1)$, \eqref{Phi1}
excludes this case.
Consequently, $u_0(\xi)\in\mathbb{F}_{q_1}\cup\{\infty\}$
for all $\xi\in S_1$,
and Lemma \ref{pre:simple} applied to $x_0$ gives
\begin{equation}
 (Q-4)\deg(x_0)\leq (Q-4)\deg(x_0)+4 \leq |S_1| \leq (q_1+1)\deg(u_0). \label{height:first-count}
\end{equation}
Now let $S_2$ be the set of $\xi\in\mathbb{P}^1(\bar{k})$ at which $u_0$ is unramified and
$u_0(\xi)\in\mathbb{F}_{q_1}$.
At each $\xi\in S_2$,
we have that $D_0$ has order $p^d$
and $u$ is regular.
If $x(\xi)\notin\F_r$, 
then $D_2$ has negative order congruent to $-\varepsilon p^d$ modulo $\ell$, which is again impossible by \eqref{Phi1}.
If $x(\xi)\in\F_r$ and 
\(x_0\) is unramified at $\xi$,
then \(x^r-x\) has order $p^b$, so $D_2$ has order \(p^b(\ell-\varepsilon p^{d-b})<0\),
again contradicting \eqref{Phi1},
as we assumed $\Phi_u(D_2)$. 
Hence each $\xi\in S_2$ must be a ramification point of \(x_0\).
Thus  Lemma \ref{pre:simple} (applied to $u_0$) and the Riemann--Hurwitz formula give that
\[
 (q_1-4)\deg(u_0)\leq (q_1-4)\deg(u_0)+4 \leq |S_2| \leq 2(\deg(x_0)-1)\leq 2\deg(x_0).
\]
Together with \eqref{height:first-count} we get
$$
 (q_1-4)(Q-4)\deg(x_0)  \leq 2(q_1+1)\deg(x_0),
$$
which is a contradiction, 
as \(q_1\ge Q\ge25\) and therefore
$$
(q_1-4)(Q-4)\geq 21(q_1-4)\geq
2(q_1-4)+19>
2(q_1+1).\qedhere
$$
\end{proof}

\subsection{The height bound predicate $\Bound$}

Given an $\ell$-pole predicate $\Phi$,
and some $C\in\mathbb{N}$, we now define a binary predicate $\Bound_C^\Phi(x,u)$. Later on we will use field elements to represent $C$ and view this as a ternary predicate.

\begin{definition}
For $C\in\mathbb{N}$    
define \(\Bound_C^\Phi(x,u)\) 
to hold if $u\notin\kappa$,
\(\mathsf{Depth}^\Phi(x,u)\) 
and there exist
$q_1,\Lambda\in p^\mathbb{N}$
with
\(Q\le q_1\le C\) and $\Phi_u(B_1)$,
where
$$
 B_0= x^p+u,\quad B_1=\frac{(u^{q_1}-u)^{\ell \Lambda}}{B_0^Q-B_0}.
$$
 \label{height:certificate}
\end{definition}

\begin{proposition}\label{height:bound}
Let $x\in K$ and $u\in K\setminus\kappa$.
Write \(u=u_0^{p^d}\), where $d$ is the depth of $u$. 
\begin{enumerate}[(a)]\setlength{\itemsep}{0pt}
\setlength{\parskip}{0pt}
\item If \(x\in k[u]\), then
$\Bound_C^\Phi(x,u)$ holds for all sufficiently large $C$.
\item If $\Bound_C^\Phi(x,u)$ holds, then
\(x\in K^{p^d}\) and \(h(x)\le C h(u)\).
\end{enumerate}
\end{proposition}

\begin{proof}
(a): 
If \(x=P(u)\) with $P\in k[T]$, then 
$\mathsf{Depth}^\Phi(x,u)$ holds by Proposition \ref{height:guard-lemma}, and
\(B:=P(T)^p+T\) is a nonconstant
polynomial with $B(u)=B_0$. 
Choose \(q_1\ge Q\) so that all roots of
\(B^Q-B\) lie in \(\mathbb{F}_{q_1}\), then choose \(\Lambda\)
large enough so that $B^Q-B$ divides $(T^{q_1}-T)^{\Lambda}$. 
Then $B_1\in k[u]$, 
and so $\Phi_u(B_1)$ holds by \eqref{Phi2}.

(b):
As $\mathsf{Depth}^\Phi(x,u)$ holds, 
$x=y^{p^d}$ for some $y\in K$ by
Proposition~\ref{height:guard-lemma}. 
Then \(B_0=(y^p+u_0)^{p^d}\) has $\delta(B_0)=d$,
in particular
\(B_0^Q-B_0\ne0\). 
The condition $\Phi_u(B_1)$ is now exactly
the condition $\Phi_u(D_1)$ from 
$\mathsf{Depth}^\Phi(B_0,u)$,
and the argument for
\eqref{height:first-count}  gives
\[
 (Q-4)\Height(B_0)/p^d\le(q_1+1)\Height(u)/p^d.
\]
Hence
\[
 \Height(x)\leq \Height(x^p)=\Height(B_0-u)
 \le \Height(B_0)+\Height(u)
 \le \left(1+\frac{q_1+1}{Q-4}\right)\Height(u)
 \le C\Height(u),
\]
as
$$
 1+\frac{q_1+1}{Q-4}\leq 1+\frac{C+1}{21} \leq \frac{C}{2}+2 \leq C. \qedhere
$$
\end{proof}

\subsection{Interpreting arithmetic}\label{arith:section}

We now follow an idea of Pheidas \cite[p.~7]{Pheidas}
to interpret arithmetic through the valuations,
starting with a translation (rather than an actual model theoretic interpretation)
from formulas in the language of the well-studied first-order reduct $(\mathbb{N},+,0,1,|_p)$ of $(\mathbb{N},+,\cdot)$.

\begin{definition}\label{def:eta}
For $u\in K\setminus\kappa$ we define a (non-canonical) map $K^\times\rightarrow\mathbb{R}$ as follows:
Write $u=u_0^{p^d}$ with $d=\delta(u)$ and $\gamma:=g_{Q}(u)$.
By Lemma \ref{pre:simple},
there exists $\xi\in\mathbb{P}^1(\bar{\kappa})$ such that $\xi$ is a simple zero of $g_{Q}(u_0)$,
i.e.~$v_\xi(g_{Q}(u_0))=1$.
Now for $z\in K^\times$ let $\eta_{u,\xi}(z):=v_\xi(z)/p^d$.
\end{definition}

\begin{definition}\label{def:D}
For an $\ell$-pole predicate $\Phi$,
define the binary predicate $N_u^\Phi(z)$ by
$$
 N_u^\Phi(z)\quad:\Longleftrightarrow\quad
 z\ne0\ \land\ \mathsf{Depth}^\Phi(z,u)\ \land\ \Phi_u(\gamma z^\ell),
$$
where again $\gamma=g_{Q}(u)$.
For fixed $u$, we denote by $N_u^\Phi$ the corresponding subset of $K$.
\end{definition}

\begin{lemma}\label{lem:domain-def}
If $\Phi$ is existentially $\Lring$-definable, then so is $N_u^\Phi(z)$.   
\end{lemma}

\begin{proof}
One substitutes the existential formulas for $\mathsf{Depth}^\Phi$ (Lemma~\ref{lem:depthdef}) and $\Phi$ into Definition~\ref{def:D}.
\end{proof}

\begin{lemma}\label{arith:values}
For $u,\xi$ as in Definition \ref{def:eta},
\(\eta_{u,\xi}(N_u^\Phi)=\mathbb N\),
and $\gamma^n\in N_u^\Phi$ with \(\eta_{u,\xi}(\gamma^n)=n\) for every $n{\in\mathbb N}$.
\end{lemma}

\begin{proof}
First note that $v_\xi(g_{Q}(u_0))=1$ implies
that $v_\xi(\gamma)=v_\xi(g_{Q}(u_0^{p^d}))=v_{\xi}(g_{Q}(u_0)^{p^d})=p^d$, so $\eta_{u,\xi}(\gamma^n)=n v_{\xi}(\gamma)/p^d=n$.
Moreover, $\gamma\in k[u]$, and so
$N_u^\Phi(\gamma^n)$ holds for all $n\in\mathbb{N}$ by Proposition~\ref{height:guard-lemma} and \eqref{Phi2}.
If $N_u^\Phi(z)$ holds, then $\mathsf{Depth}^\Phi(z,u)$ implies $z=z_0^{p^d}$ for some $z_0$
by Proposition \ref{height:guard-lemma}.
If $\eta_{u,\xi}(z)<0$, then $v_\xi(\gamma z^\ell)=p^d(1+\ell v_\xi(z_0))$, which
is negative and prime to $\ell$, contradicting \eqref{Phi1}.
Thus $\eta_{u,\xi}(z)=v_\xi(z_0)\in\mathbb{N}$.
\end{proof}

\begin{definition}
On \(\mathbb N\) write \(m\mid_p n\) if \(n=p^j m\) or \(m=p^j n\)
for some \(j\ge0\),
and let $\mathfrak{L}_p=\{+,|_p,0,1\}$.
\end{definition}

\begin{proposition}\label{prop:DPRM_Lp}
Every computable $R\subseteq\mathbb{N}^{n}$
is definable by a positive existential $\Lp$-formula.
\end{proposition}

\begin{proof}
This follows from the DPRM theorem \cite[\S5.7, (5.7.1)]{DPRM},
as multiplication is positive-existentially $\Lp$-definable by
\cite[Theorem~4.3(1)]{PPV}.
\end{proof}

\begin{definition}\label{def:translation}
For an existentially $\Lring$-definable pole predicate $\Phi$,
we recursively define a computable map $\theta\mapsto\theta^\Phi$ from positive existential $\mathfrak{L}_p$-formulas
to existential $\Lring$-formulas as follows, using a fresh variable $u$ and writing $t_1,t_2$ for terms and $x$ for a variable:
\begin{itemize}\setlength{\itemsep}{0pt}
\setlength{\parskip}{0pt}
\item $0^\Phi := 1$, $1^\Phi := u^Q-u$, $x^\Phi := x$ 
\item $(t_1+t_2)^\Phi := t_1^\Phi t_2^\Phi$
\item $(t_1=t_2)^\Phi := t_1^\Phi=t_2^\Phi$
\item $(t_1|_pt_2)^\Phi := \mathcal{F}_u^\Phi(t_1^\Phi,t_2^\Phi)\vee\mathcal{F}_u^\Phi(t_2^\Phi,t_1^\Phi) $
\item $(\psi\mathbin{\star}\chi)^\Phi:=\psi^\Phi\mathbin{\star}\chi^\Phi$ for $\star\in\{\wedge,\vee\}$
\item $(\exists x \psi)^\Phi := \exists x(N_u^\Phi(x)\wedge \psi^\Phi)$
\end{itemize}
Note that if $\theta$ has free variables $x_1,\dots,x_l$, then $\theta^\Phi$ has free variables among $x_1,\dots,x_l,u$, and we write $\theta_u^\Phi(x_1,\dots,x_l)$ for $\theta^\Phi(x_1,\dots,x_l,u)\wedge\bigwedge_{i=1}^l N_u^\Phi(x_i)$.
\end{definition}

\begin{proposition}\label{arith:translation}
Let $\Phi$ be an existentially $\Lring$-definable pole predicate,  $u\in K\setminus\kappa$, $\gamma=g_{Q}(u)$, and $\xi$ as in Definition \ref{def:eta}.
For every positive-existential $\mathfrak{L}_p$-formula \(\theta(x_1,\ldots,x_l)\),
\begin{enumerate}[(a)]\setlength{\itemsep}{0pt}
\setlength{\parskip}{0pt}
\item if $z_1,\dots,z_l\in N_u^\Phi$ and $K\models\theta^\Phi_u(z_1,\ldots,z_l)$, then $\mathbb N\models\theta(\eta_{u,\xi}(z_1),\ldots,\eta_{u,\xi}(z_l))$, and \label{arith:sound}
\item if $n_1,\dots,n_l\in\mathbb{N}$ and $\mathbb N\models\theta(n_1,\ldots,n_l)$, then  $K\models\theta^\Phi_u(\gamma^{n_1},\ldots,\gamma^{n_l})$.           \label{arith:complete}
\end{enumerate}
\end{proposition}

\begin{proof}
Write $\eta:=\eta_{u,\xi}$.

(a):
Let $z_i\in N_u^\Phi$ and put $n_i:=\eta(z_i)$. Lemma~\ref{arith:values} gives $n_i\in\mathbb N$ and $\eta(\gamma)=1$.
For every $\Lp$-term $t$, we have $t^\Phi(\mathbf{z})\neq 0$ and
\begin{equation}\label{eq:eta_t}
    \eta(t^\Phi(\mathbf z))=t(\mathbf n).
\end{equation}
This follows by induction on terms,
as Definition~\ref{def:translation} sends $0,1$ to $1,\gamma$, respectively, and translates a sum as a product,
and $\eta(1)=0$, $\eta(\gamma)=1$, and $\eta(ab)=\eta(a)+\eta(b)$.
The claim 
that $\theta_u^\Phi(\mathbf{z})$ implies $\theta(\mathbf{n})$
then follows by induction on $\theta$:
If $\theta$ is $t_1=t_2$ or $\psi\star\chi$, it follows immediately from \eqref{eq:eta_t} respectively the induction hypothesis.
If $\theta$ is $t_1|_pt_2$, assume without loss of generality that $\mathcal{F}_u^\Phi(t_1^\Phi(\mathbf{z}),t_2^\Phi(\mathbf{z}))$ holds, i.e.~$t_2^\Phi(\mathbf{z})=(t_1^\Phi(\mathbf{z}))^{p^j}$ for some $j\geq0$;
thus $t_2(\mathbf{n})=p^jt_1(\mathbf{n})$ by \eqref{eq:eta_t}, and so $\theta(\mathbf{n})$ holds.
If $\theta$ is $\exists x\psi$,
then $\psi^\Phi_{u}(x,\mathbf{z})$ holds for some $x\in N_u^\Phi$, and thus
$\psi(\eta(x),\mathbf{n})$ holds 
by induction hypothesis,
so $\theta(\mathbf{n})$ holds.

(b):
Let $z_i:=\gamma^{n_i}$ and recall that $z_i\in N_u^\Phi$ by Lemma \ref{arith:values}.
Induction on $\Lp$-terms immediately gives
\begin{equation}\label{eq:tPhi}
\gamma^{t(\mathbf n)}=t^\Phi(\mathbf{z}),
\end{equation}
and then the claim that $\theta(\mathbf{n})$ implies $\theta_u^\Phi(\mathbf{z})$ follows by induction on $\theta$:
If $\theta$ is $t_1=t_2$ or $\psi\star\chi$, this follows again immediately from \eqref{eq:tPhi} respectively the induction hypothesis.
If $\theta$ is $t_1|_pt_2$, then without loss of generality $t_2(\mathbf{n})=p^jt_1(\mathbf{n})$ for some $j\geq 0$, so $\gamma^{t_2(\mathbf{n})}=(\gamma^{t_1(\mathbf{n})})^{p^j}$, and thus
$\mathcal{F}_u^\Phi(t_1^\Phi(\mathbf{z}),t_2^\Phi(\mathbf{z}))$ 
and therefore $\theta_u^\Phi(\mathbf{z})$ hold.
If $\theta$ is $\exists x\psi$,
there exists $m\in\mathbb{N}$ such that $\psi(m,\mathbf{n})$ holds, so $\psi_u^\Phi(\gamma^{m},\mathbf{z})$ holds by induction hypothesis,
and since $\gamma^{m}\in N_u^\Phi$,
this shows that $\theta_u^\Phi(\mathbf{z})$ holds.
\end{proof}

\begin{proposition}\label{arith:undecidable}
If there exists an existentially $\Lring$-definable pole predicate,
there is a computable reduction from 
 Hilbert's tenth problem over \(\mathbb N\)
to ${\rm Th}_\exists(K)$, for each fixed $K$.
\end{proposition}

\begin{proof}
Fix an existentially $\Lring$-definable $\ell$-pole predicate $\Phi$.
Given a positive existential
$\{+,\cdot,0,1\}$-sentence $\varphi$,
combine the 
positive-existential $\Lp$-definition of multiplication from \cite[Theorem~4.3(1)]{PPV}
with the computable translation from Definition \ref{def:translation} to get an existential $\Lring$-formula $\varphi^0(u)$, and let $\varphi':=\exists u(u^q\ne u\wedge\varphi^0(u))$. 
We claim that $\mathbb{N}\models\varphi$
if and only if $K\models\varphi'$.
Indeed, if $K\models\varphi'$, there is $u\in K\setminus\kappa$ such that $\varphi^0(u)$ holds,
so if we fix any $\xi$ according to Definition \ref{def:eta}, then 
Proposition \ref{arith:translation}(a) for $l=0$ gives that $\mathbb{N}\models\varphi$.
Conversely, if $\mathbb{N}\models\varphi$, then
Proposition \ref{arith:translation}(b) applied with $l=0$ and  $u=t$ gives that $K\models\varphi'$.
\end{proof}

It follows already from this and the
Davis--Putnam--Robinson--Matiyasevich theorem \cite{DPRM} 
that ${\rm Th}_\exists(K)$ is undecidable,
assuming the existence of an existentially $\Lring$-definable pole predicate,
but we will obtain stronger results later, cf.~Corollary \ref{cor:intro_undec}.

\begin{corollary}\label{arith:bound}
If there is an existentially $\Lring$-definable pole predicate $\Phi$,
there is an existential $\Lring$-formula ${\Bound}^{\Phi}(x,u,c)$ such that, for each $u\in K\setminus\kappa$,
\begin{enumerate}[(a)]\setlength{\itemsep}{0pt}
\setlength{\parskip}{0pt}
\item
if ${\Bound}^{\Phi}(x,u,c)$ holds, then $c\in N_u^\Phi$ and $\Bound^\Phi_{\eta_{u,\xi}(c)}(x,u)$ holds for every $\xi$ as in Definition~\ref{def:eta}, and
\item
for each $C\in\mathbb N$,
${\Bound}^{\Phi}(x,u,\gamma^C)$ holds if and only if $\Bound_C^\Phi(x,u)$ holds, where $\gamma=g_{Q}(u)$.
\end{enumerate}
Moreover, if $u\in\kappa$ and $\Bound^\Phi(x,u,c)$ holds, then $x\in\kappa$.
\end{corollary}

\begin{proof}
Use  $B_0=x^p+u$ as in Definition~\ref{height:certificate}.
Let $\Bound^\Phi(x,u,c)$ be the formula
\begin{eqnarray*}
    N_u^\Phi(c)\wedge\mathsf{Depth}^\Phi(x,u)
   \wedge\exists U,W,r&\Big(&\mathcal{F}_u^\Phi(u^Q,U)\wedge \mathcal{F}_u^\Phi(U-u,W)\\
 &&\wedge W\ne0\wedge N_u^\Phi(r)\wedge c=g_{Q}(U)r\wedge
       \Phi_u\Big(\frac{W^\ell}{B_0^Q-B_0}\Big)\Big).
\end{eqnarray*}
This is an existential $\Lring$-formula by Proposition~\ref{pre:directed} and Lemmas~\ref{lem:depthdef} and~\ref{lem:domain-def}.

(a): If $\Bound^\Phi(x,u,c)$ holds,
then there are $q_1,\Lambda\in p^\mathbb{N}$
with $q_1\geq Q$, $U=u^{q_1}$, $W=(U-u)^\Lambda$,
and $r\in N_u^\Phi$ with $c=g_{Q}(U)r=\gamma^{q_1}r$.
By Lemma~\ref{arith:values} and since $\eta_{u,\xi}$ is a valuation,
$C:=\eta_{u,\xi}(c)=q_1+\eta_{u,\xi}(r)\ge q_1$.
Thus $\Bound_C^\Phi(x,u)$ holds.

(b):
As $\eta_{u,\xi}(\gamma^C)=C$ by Lemma~\ref{arith:values},
the implication from left to right follows from (a). For the other implication,
 given witnesses $q_1,\Lambda$ for $\Bound_C^\Phi(x,u)$, take
$U:=u^{q_1}$, $W:=(U-u)^\Lambda$ and $r:=\gamma^{C-q_1}$.
Since $u\notin\kappa$ is nonconstant and $q_1\ge Q>1$, we have $W\ne0$.
Then
$g_{Q}(U)r=c:=\gamma^C$, and
$r,c\in N_u^\Phi$ by Lemma~\ref{arith:values},
and so $\Bound^\Phi(x,u,\gamma^C)$ holds.

Finally, suppose $u\in\kappa$ and $\Bound^\Phi(x,u,c)$ holds.
Then $\mathcal{F}_u^\Phi(u^Q,U)$ implies
that $U\in\kappa$,
and $\mathcal{F}_u^\Phi(U-u,W)$ implies that $W\in\kappa$.
If $x\notin\kappa$, 
we could write $B_0=x^p+u=y^{p^m}$ with $m=\delta(B_0)$.
By Lemma~\ref{pre:simple}, there is a geometric point $P$ at which $y$ is unramified and $y(P)\in\mathbb{F}_Q$.
Then $v_P(B_0^Q-B_0)=p^m v_P(y^Q-y)=p^m$, so
$v_P(W^\ell/(B_0^Q-B_0))=-p^m$, 
which is negative and prime to $\ell$,
contradicting \eqref{Phi1}.
\end{proof}

\subsection{The power predicate ${\rm Pow}$}\label{pow:sec}

Fix $u\in K\setminus\kappa$, and let $d=\delta(u)$, $u_0$, $\gamma$ and $\xi$ be as in Definition~\ref{def:eta}.
For $z\in N_u^\Phi$ we write $\bar{z}$ for $\eta_{u,\xi}(z)$,
and for $n\in\mathbb{N}$ we write $\underline{n}$ for $\gamma^n$,
but keep in mind that $\bar{z}$ depends on $u$ and $\xi$, and $\underline{n}$ depends on $u$.

\begin{lemma}\label{pow:sync-lemma}
There is an existential $\Lring$-formula
\(\mathcal P_u^\Phi(s,s',z)\) 
such that for $z\in N_u^\Phi$, $s,s'\in K$,
if $\mathcal{P}_u^\Phi(s,s',z)$ holds, then
\(s'=s^{p^{\bar{z}}}\),
and
$\mathcal{P}_u^\Phi(s,s^{p^n},\underline{n})$ holds for every $n\in\mathbb{N}$ and $s\in K$.
\end{lemma}

\begin{proof}
By Proposition~\ref{prop:DPRM_Lp} there is a positive-existential $\Lp$-formula $E(n,m)$ such that $E(n,m)$ if and only if $m=p^n$.
Let $\mathcal{P}_u^\Phi$ be the $\Lring$-formula
$\exists\gamma'\,(E_u^\Phi(z,\gamma')\wedge D^\Phi(\gamma,\gamma',s,s'))$,
where $D^\Phi$ is the formula from Lemma \ref{pre:common-exponent}.
For $n\in\mathbb{N}$, $s\in K$ and $s':=s^{p^n}$, $z:=\underline{n}=\gamma^n$
each conjunct is satisfied with $\gamma':=\gamma^{p^n}$,
by Proposition \ref{arith:translation}(b) and Lemma~\ref{pre:common-exponent}.
Conversely, if $z\in N_u^\Phi$, $s,s',\gamma'\in K$ such that every conjunct is satisfied, then
$\overline{\gamma'}=p^{\bar{z}}$ by Proposition \ref{arith:translation}(a)
and 
$\gamma'=\gamma^{p^i}$,
$s'=s^{p^i}$ for some $i\geq0$ by Lemma~\ref{pre:common-exponent}, since $\gamma$ is nonconstant.
In particular, 
$p^{\bar{z}}=\overline{\gamma'}=p^i$, hence $\bar{z}=i$.
\end{proof}

\begin{proposition}\label{pow:power}
There is an existential $\Lring$-formula $\Pow_u^\Phi(b,b',z)$ such that,
for $b\in\{\gamma,1+\gamma\}$ and $u\in K\setminus\kappa$, 
\begin{enumerate}[(a)]\setlength{\itemsep}{0pt}
\setlength{\parskip}{0pt}
\item if $\Pow_u^\Phi(b,b',z)$ holds for $z\in N_u^\Phi$ and $b'\in K$, then $b'=b^{\bar z}$, and
\item $\Pow_u^\Phi(b,b^n,\underline n)$ holds for every
$n\in\mathbb N$.
\end{enumerate}
\end{proposition}

\begin{proof}
By Proposition~\ref{prop:DPRM_Lp}
there is a 
positive-existential $\Lp$-formula $R(n,C,m,e)$ 
defining 
\begin{equation}\label{pow:size}
 e=mn\ \land\ (p^m-5)Q>C+nQ .
\end{equation}
With $\mathcal P_u^\Phi$ as in Lemma~\ref{pow:sync-lemma}, 
let $\Pow_u^\Phi(b,b',z)$ be the $\Lring$-formula
\begin{eqnarray*}
 \exists c,i,j,a,a',b_1,b_2,x_1,x_2\,&\Bigl(&
  ba'=ab_1\wedge R_u^\Phi(z,c,i,j)\land\Bound^\Phi(b',u,c)          \notag\\
 &&\wedge\mathcal P_u^\Phi(a,a',i)\land\mathcal P_u^\Phi(b,b_1,j)
             \land\mathcal P_u^\Phi(b,b_2,i)                     
             \\
 &&\wedge (b_2-b)x_1=(b'-a)^\ell\land\Phi_u(x_1)\notag\\
 &&\wedge (b-1)x_2=b'-1\land\Phi_u(x_2)
 \quad\Bigr).
\end{eqnarray*}

(b): Let $n\in\mathbb N$, $z=\underline n$ and $b'=b^n$.
Since $b'\in k[u]$, Proposition~\ref{height:bound}(a) and
Corollary~\ref{arith:bound}(b) give $C\in\mathbb{N}$ such that
$\Bound^\Phi(b',u,\underline{C})$ holds. 
Choose $m\ge1$ large enough for 
\eqref{pow:size}
and put $B:=p^m$ and $H:=(B^n-1)/(B-1)=1+B+\dots+B^{n-1}$.
Take $c:=\underline{C}$, $i:=\underline m$, $j:=\underline{mn}$, and
$a:=b^H$, $a':=a^B$, $b_1:=b^{B^n}$, $b_2:=b^B$.
Then $R_u^\Phi(z,c,i,j)$ holds by Proposition~\ref{arith:translation}(b),
the three conjuncts with $\mathcal{P}_u^\Phi$ hold by
Lemma~\ref{pow:sync-lemma}, 
and $ba'=ab_1$ follows from $1+BH=H+B^n$.
We have $H\equiv n\bmod(B-1)$, and thus $T^n-T^H$ vanishes on $\mathbb F_B$.
Hence $T^B-T$ divides
$T^n-T^H$,
and thus
$x_1:=\frac{(b'-a)^\ell}{b^B-b}\in k[b]\subseteq k[u]$,
which by \eqref{Phi2} implies that $\Phi_u(x_1)$ holds.
Similarly, 
$x_2:=\frac{b^n-1}{b-1}\in k[u]$
and $\Phi_u(x_2)$ holds.

(a): Suppose the formula holds and fix witnesses. Write $n:=\bar z$, $C:=\bar c$, $m:=\bar i$.
By Proposition~\ref{arith:translation}(a), \eqref{pow:size} holds with $e:=\bar j=mn$. 
Set $B:=p^m$ and $H:=(B^n-1)/(B-1)$ as above. Here \eqref{pow:size} implies $B>5$, and $b$ is nonconstant, so $b^B\ne b$.
Lemma~\ref{pow:sync-lemma} gives $a'=a^B$, $b_1=b^{B^n}$ and $b_2=b^B$.
The equality $ba'=ab_1$ gives $a=0$ or $a^{B-1}=b^{B^n-1}$.
Thus $a=\zeta b^H$ with $\zeta\in\mathbb F_B\cap\kappa$.
Corollary~\ref{arith:bound}(a) and Proposition~\ref{height:bound}(b)
give $b'\in K^{p^d}$ and $h(b')\le C h(u)$.
Put $d_u=\deg(u_0)$ and write $b=\gamma+\iota$ with $\iota\in\{0,1\}$.
Then $b=b_0^{p^d}$ with $b_0=u_0^Q-u_0+\iota$. 
This is a separable map of degree $Qd_u$
with the same poles as $u$. 
By Lemma~\ref{pre:simple}
there are at least $(B-5)Qd_u+4$ geometric points $P$ at which $b_0$
is unramified and $b_0(P)\in\mathbb F_B^\times$. At each such $P$,
$u$ is regular and $b_2-b=(b_0^B-b_0)^{p^d}$ has order $p^d$.
If $v_P(b'-a)\le0$, then $(b_2-b)x_1=(b'-a)^\ell$ would 
give that $v_P(x_1)=\ell v_P(b'-a)-p^d$,
which is negative and prime to $\ell$, contradicting
\eqref{Phi1}. 
Thus
$b'(P)=a(P)=\zeta b(P)^H=\zeta b(P)^n$,
since $b(P)\in\mathbb F_B^\times$. 
As $b,b'\in K^{p^d}$ and $\zeta\in\kappa\subseteq K^{p^d}$,
also $b'-\zeta b^n\in K^{p^d}$.
If $y:=b'-\zeta b^n\neq 0$, each $P$ as above 
has $v_P(y)\geq p^d$,
leading to the contradiction
\[
 {\rm deg}(y)_\infty=h(y)\leq h(b')+n h(b)\le (C+nQ)p^d d_u
 \stackrel{\eqref{pow:size}}{<} (B-5)Qd_up^d \leq {\rm deg}(y)_0.
\]
Hence $b'=\zeta b^n$.
Finally, $g_\iota(T):=g_Q(T)+\iota-1$ has $Q$ distinct roots. By Lemma~\ref{pre:simple}
there is a geometric point $P$ such that $u_0$ is unramified at $P$ and $g_\iota(u_0(P))=0$.
Then $u$ is regular at $P$, $v_P(b-1)=p^d$ since $b-1=g_\iota(u_0)^{p^d}$, and
$b(P)=1$.
If $\zeta\ne1$, then $b'(P)-1=\zeta-1\ne0$, so
$(b-1)x_2=b'-1$ implies
$v_P(x_2)=-p^d$, again contradicting
\eqref{Phi1}. 
Thus $b'=b^n=b^{\bar z}$.
\end{proof}

\subsection{Coding polynomials and defining \texorpdfstring{$k[u]$}{k[u]}}\label{pack:section}

Fix $u\in K\setminus \kappa$
and again write $u=u_0^{p^d}$ with $d=\delta(u)$.
Then $K_u:=K^{p^d}=\kappa(t^{p^d})$
is a rational
function field over \(\kappa\), in which \(u\) defines a separable
map of degree \(d_u:={\rm deg}(u_0)\);
the function \(\gamma=g_Q(u)\) is separable in \(K_{u}\), of degree \(Qd_u\), and
has exactly the same poles as \(u\).

\begin{remark}\label{pack:heights}
Heights of elements of \(K_{u}\), computed as
degrees of pole divisors in \(K_{u}\), are their heights in \(K\) divided
by \(p^d\). Every place of \(K_{u}\) has ramification index \(p^d\) in
\(K\). Thus a pole of order prime to $\ell$ in $K_{u}$ retains that property in $K$.
\end{remark}

Let $\rho:=\varepsilon+1$, i.e.~$\rho=2$ when $p$ is odd and $\rho=3$ when $p=2$. Let
$\nu:=v_\rho(p^2-1)$ and $\lambda:=\rho^\nu$.
For example, $\lambda=3$ for $p=2$, and $\lambda=8$ for $p=3,5$. 

\begin{definition}
For $f=\sum_{i=0}^na_iT^i\in k[T]$, where $a_i\in\{0,\dots,p-1\}$, 
we define its {\bf code} as
$\ulcorner f\urcorner:=\sum_{i=0}^na_ip^i\in\mathbb{N}$.
\end{definition}

\begin{lemma}\label{pack:congruences}
For every $f\in k[T]$ and every positive $\beta\equiv1\bmod \lambda$, there is $f_*\in k[T]$ such that, for every sufficiently large $M=\rho^m$, some $N\in\mathbb N$ satisfies
\begin{equation}\label{pack:congs}
 (1+T)^N\equiv f_*(T)\pmod{T^M-1},\qquad
 f_*(T)\equiv1+T^\beta f(T^{\lambda})\pmod{T^{2\beta}}.
\end{equation}
\end{lemma}

\begin{proof}
Write $f(T)=\sum_{i=0}^D a_i T^i$ with $0\le a_i<p$.
Then
$$
 f_*(T):=\prod_{i=0}^D(1+T^{\beta+\lambda i})^{a_i} = \prod_{i=0}^D(1+a_iT^{\beta+\lambda i}+\dots)=1 + \sum_{i=0}^Da_iT^{\beta+\lambda i}+\dots
$$ 
immediately satisfies the second congruence.
For $m>\nu$ the powers of $p^2$ exhaust the units congruent to $1\bmod \lambda$ modulo $\rho^m$. Indeed, $v_\rho((p^2)^{\rho^j}-1)=\nu+j$ for $j\ge0$. For $\rho=2$ this follows by successive squaring, since $p^2\equiv1\bmod8$. For $\rho=3$ we have $p^2=4$ and $y^2+y+1\equiv3\bmod9$ whenever $y\equiv1\bmod3$. Thus the order of $p^2$ is $\rho^{m-\nu}$, the size of the subgroup. For $M>\beta+\lambda D$ choose $e_i\ge0$ with $p^{e_i}\equiv\beta+\lambda i\bmod M$. Taking $N:=\sum_i a_i p^{e_i}$ gives the first congruence by $(1+T)^{p^{e_i}}=1+T^{p^{e_i}}$. Compare \cite[proof of Proposition~5.32]{PastenDPRM}.
\end{proof}

\begin{proposition}\label{pack:encoded}
There is an existential $\Lring$-formula $\Pi_u^\Phi(c,x)$
such that, for $u\in K\setminus\kappa$, $c,x\in K$, the following holds:
\begin{enumerate}[(a)]\setlength{\itemsep}{0pt}
\setlength{\parskip}{0pt}
\item If $\Pi_u^\Phi(c,x)$ holds, then $x=f(\gamma^\lambda)$ for the polynomial $f\in k[T]$ with $\ulcorner f\urcorner=\bar c$, for every $\xi$ as in Definition~\ref{def:eta}. 
\item For every $f\in k[T]$, $\Pi_u^\Phi(\underline n,f(\gamma^\lambda))$ holds with $n=\ulcorner f\urcorner$.
\end{enumerate}
If $u\in\kappa$ and $\Pi_u^\Phi(c,x)$ holds, then $x\in\kappa$.
\end{proposition}

\begin{proof}
Write ${\rm deg}'(f):=\max\{0,\deg f\}$.
For $n=\ulcorner f\urcorner$ and $n_*=\ulcorner f_*\urcorner$, let
$R(n,n_*,N,M,\beta,\allowbreak C_x,C_W)$ hold if and only if $p\nmid M$, $M,\beta\ge1$,
the congruences \eqref{pack:congs} hold, and
\begin{equation}\label{pack:bounds}
 \beta(Q-4)>C_x+Q\lambda {\rm deg}'(f),\qquad
 Q(M-4)>C_W+Q{\rm deg}'(f_*).
\end{equation}
Since $R$ is computable, it has a positive-existential $\Lp$-definition by
Proposition~\ref{prop:DPRM_Lp}.
Write $R_u^\Phi$ for its translation as in Definition~\ref{def:translation}.
With $\mathbf z=(c_*,z_N,z_M,z_\beta,z_{C_x},z_{C_W})$, define $\Pi_u^\Phi(c,x)$ as the existential $\Lring$-formula
\begin{equation}\label{pack:tests}
\begin{aligned}
  \exists\mathbf z,U,V,W,Y,x_1,x_2\,\Bigl(\;&R_u^\Phi(c,\mathbf z)\wedge\Bound^\Phi(x,u,z_{C_x})\wedge\Bound^\Phi(W,u,z_{C_W})\\
 &\wedge\Pow_u^\Phi(1+\gamma,U,z_N)\wedge\Pow_u^\Phi(\gamma,V,z_M)
          \wedge\Pow_u^\Phi(\gamma,Y,z_\beta)\\
 &\wedge V\ne1\wedge(V-1)x_1=(W-U)^\ell\wedge\Phi_u(x_1)\\
 &\wedge Y\ne0\wedge Y^2x_2=W-1-Yx\wedge\Phi_u(\gamma x_2^\ell)\quad \Bigr).
\end{aligned}
\end{equation}

(a): Suppose $\Pi_u^\Phi(c,x)$ holds and fix witnesses to \eqref{pack:tests}.
Let $\xi$ be any point as in Definition~\ref{def:eta}, 
and let $f,f_*\in k[T]$
be the polynomials with codes $\bar c,\overline{c_*}$ at $\xi$, respectively,
and write $N=\overline{z_N}$, $M=\overline{z_M}$, etc. 
By Proposition~\ref{arith:translation}(a),
$R_u^\Phi(c,\mathbf z)$ implies that
\eqref{pack:congs} and \eqref{pack:bounds} hold,
and the second line of \eqref{pack:tests}
gives $U=(1+\gamma)^N$, $V=\gamma^M$ and $Y=\gamma^\beta$
by Proposition~\ref{pow:power}(a).
We compute heights, divisor degrees and valuations below in $K_u$, using Remark~\ref{pack:heights} to apply \eqref{Phi1} in $K$.
By Corollary~\ref{arith:bound}(a) and Proposition~\ref{height:bound}(b),
$\Bound^\Phi(x,u,z_{C_x})\wedge\Bound^\Phi(W,u,z_{C_W})$
implies that $W,x\in K_u$,
$h(W)\leq C_Wd_u$, $h(x)\leq C_xd_u$.
Lemma~\ref{pre:simple} gives at least $Q(M-4)d_u$ 
geometric points $P$
at which $\gamma$ is unramified
and $\gamma(P)\in\mu_M$, the $M$-th roots of  unity.
For each such point,
$v_P(V-1)=1$ and $v_P(u)\geq0$.
If $v_P(W-U)\leq 0$, 
we would get that $v_P(x_1)=\ell v_P(W-U)-1$
is negative and coprime to $\ell$,
contradicting \eqref{Phi1}.
Hence $W(P)=U(P)=f_*(\gamma)(P)$ by \eqref{pack:congs}. 
It follows that $W=f_*(\gamma)$,
since otherwise
$$ 
{\rm deg}(W-f_*(\gamma))_\infty=h(W-f_*(\gamma))\leq(C_W+Q{\rm deg}'(f_*))d_u\stackrel{\eqref{pack:bounds}}{<}Q(M-4)d_u\leq{\rm deg}(W-f_*(\gamma))_0.
$$
By Lemma~\ref{pre:simple}
there are at least $(Q-4)d_u$ many geometric points $P$
at which $u$ is unramified and $u(P)\in\mathbb{F}_Q$,
hence $v_P(\gamma)=1$.
For each of them,
$\Phi_u(\gamma x_2^\ell)$ implies that
$v_P(x_2)=v_P((W-1-Yx)/Y^2)\geq0$,
since $v_P(x_2)=j<0$ would give $v_P(\gamma x_2^\ell)=1+\ell j$ negative and prime to $\ell$.
By \eqref{pack:congs},
$v_P((W-1-Yf(\gamma^\lambda))/Y^2)\geq 0$,
and thus
$$
 0\leq v_P((W-1-Yf(\gamma^\lambda))/Y^2-x_2)=v_P((x-f(\gamma^\lambda))/Y),
$$ 
so $v_P(x-f(\gamma^\lambda))\geq\beta$.
It follows that $x=f(\gamma^\lambda)$, since otherwise
$$
 {\rm deg}(x-f(\gamma^\lambda))_\infty=h(x-f(\gamma^\lambda))\leq (C_x+Q\lambda {\rm deg}'(f))d_u
 \stackrel{\eqref{pack:bounds}}{<}\beta(Q-4)d_u\leq{\rm deg}(x-f(\gamma^\lambda))_0.
$$ 

(b): Let $f\in k[T]$ and put $n=\ulcorner f\urcorner$ and $x=f(\gamma^\lambda)$.
By Proposition~\ref{height:bound}(a) and Corollary~\ref{arith:bound}(b),
$\Bound^\Phi(x,u,\underline{C_x})$ holds
for every large enough $C_x\in\mathbb{N}$.
Fix such a $C_x$ and put $z_{C_x}:=\underline{C_x}$.
Choose
$\beta\equiv1\bmod \lambda$ large enough for the first inequality in \eqref{pack:bounds}.
Take $f_*$ from Lemma~\ref{pack:congruences},
let $W:=f_*(\gamma)$,
and let $C_W$ be large enough such that
$\Bound^\Phi(W,u,z_{C_W})$ holds for $z_{C_W}:=\underline{C_W}$.
Now choose $M=\rho^m$ large enough for 
Lemma~\ref{pack:congruences}
and for the second inequality in \eqref{pack:bounds}, and take the corresponding $N$ from Lemma~\ref{pack:congruences}.
Let $c_*:=\underline{\ulcorner f_*\urcorner}$, $z_N:=\underline{N}$, $z_M:=\underline{M}$, $z_\beta:=\underline{\beta}$.
Take $U:=(1+\gamma)^N$, $V:=\gamma^M$ and $Y:=\gamma^\beta$.
Proposition~\ref{arith:translation}(b), Corollary~\ref{arith:bound}(b) and
Proposition~\ref{pow:power}(b) give the first two lines of \eqref{pack:tests}.
Since $\gamma\notin\kappa$ and $M,\beta\ge1$,
we have $V\ne1$ and $Y\ne0$. 
By \eqref{pack:congs},
$x_1:=(W-U)^\ell/(V-1)\in k[u]$ and $x_2:=(W-1-Yx)/Y^2\in k[u]$,
so \eqref{Phi2} gives $\Phi_u(x_1)$ and $\Phi_u(\gamma x_2^\ell)$.
Thus $\Pi_u^\Phi(\underline n,x)$ holds.

Finally, if $u\in\kappa$ and $\Pi_u^\Phi(c,x)$ holds, the conjunct $\Bound^\Phi(x,u,z_{C_x})$ in \eqref{pack:tests} gives $x\in\kappa$ by Corollary~\ref{arith:bound}.
\end{proof}

\begin{proposition}\label{pack:ring}
There is an existential $\Lring$-formula $\mathsf{Eval}_u^\Phi(c,x)$,
depending only on $p$, $\ell$ and the formula for $\Phi$,
such that, for $u\in K\setminus\kappa$ and $c,x\in K$, the following holds:
\begin{enumerate}[(a)]\setlength{\itemsep}{0pt}
\setlength{\parskip}{0pt}
\item If $\mathsf{Eval}_u^\Phi(c,x)$ holds, then $x=f(u)$ for the $f\in k[T]$ with $\ulcorner f\urcorner=\bar c$ at every $\xi$ as in Definition~\ref{def:eta}.
\item $\mathsf{Eval}_u^{\Phi}(\underline n,f(u))$ holds for every $f\in k[T]$ with $n=\ulcorner f\urcorner$.
\end{enumerate}
In particular, $\exists c\,\mathsf{Eval}_u^{\Phi}(c,x)$ defines $k[u]$ for every $u\notin\kappa$.
For $u\in\kappa$, $\mathsf{Eval}_u^\Phi(c,x)$ implies $x\in\kappa$.
\end{proposition}

\begin{proof}
Since $g_Q(T)^\lambda$ is monic of degree $D_0:=Q\lambda$, successive subtraction of leading terms gives, for each $f\in k[T]$,
$f_0,\ldots,f_{D_0-1}\in k[T]$ with
$$
 f(T)=\sum_{j=0}^{D_0-1}T^j f_j(g_Q(T)^\lambda). 
$$ 
Note that $f_0,\ldots,f_{D_0-1}$ are uniquely determined,
as comparing degrees modulo $D_0$ shows.
By Proposition~\ref{prop:DPRM_Lp}, this computable relation on $\ulcorner f\urcorner,\ulcorner f_0\urcorner,\ldots,\ulcorner f_{D_0-1}\urcorner$ has a positive-existential $\Lp$-definition $\Delta$. Write $\Delta_u^\Phi$ for its translation according to Definition \ref{def:translation}. 
Let $\mathsf{Eval}_u^\Phi(c,x)$ be the $\Lring$-formula
\begin{equation}\label{pack:answer}
  \exists(c_j,x_j)_{j<D_0}\ \Bigl(\Delta_u^\Phi(c,(c_j)_j)
 \wedge x=\sum_{j<D_0}u^j x_j\wedge\bigwedge_{j<D_0}\Pi_u^\Phi(c_j,x_j)\Bigr).
\end{equation}
(a): Suppose $u\notin\kappa$ and $\mathsf{Eval}_u^\Phi(c,x)$ holds.
Fix $\xi$ as in Definition~\ref{def:eta}. By Proposition~\ref{arith:translation}(a),
the polynomials $f,f_0,\ldots,f_{D_0-1}$ with codes $\bar c,\overline{c_0},\ldots,\overline{c_{D_0-1}}$ at $\xi$ satisfy the above decomposition.
By Proposition~\ref{pack:encoded}(a) at the same $\xi$, $x_j=f_j(\gamma^\lambda)$ for every $j$, so $x=f(u)$.
Since $u$ is transcendental over $k$, $x$ determines $f$ independently of $\xi$.

(b): For $u\notin\kappa$ and $f\in k[T]$, 
let $c:=\underline{\ulcorner f\urcorner}$, $c_j:=\underline{\ulcorner f_j\urcorner}$ for $j=0,\dots,D_0-1$,
and put $x_j:=f_j(\gamma^\lambda)$.
Then Propositions~\ref{arith:translation}(b) and~\ref{pack:encoded}(b) give that $\mathsf{Eval}_u^\Phi(\underline n,f(u))$ holds for $n=\ulcorner f\urcorner$.

Now suppose that $u\in\kappa$ and $\mathsf{Eval}_u^\Phi(c,x)$ holds.
For each $x_j$ in \eqref{pack:answer},
$\Pi_u^\Phi(c_j,x_j)$
implies that
$x_j\in\kappa$ by Proposition~\ref{pack:encoded}.
Hence $x=\sum_{j<D_0}u^j x_j\in\kappa$.
\end{proof}

\subsection{Defining \texorpdfstring{$\kappa[u]$}{\unichar{954}[u]}}\label{sec:coefficients}

We now pass from $k[u]$ to $\kappa[u]$.
For fixed $\kappa$ this could easily be achieved by quantifying over a generator or a basis, but we want 
$\phi_p$ to work uniformly for all $\kappa$.

\begin{definition}\label{def:AS}
Write $\wp(y)=y^p-y$ and write $[z]$ for the class of $z$ in the additive quotient $K/\wp(K)$.    
Let $\mathsf{AS}_p(z,z')$ denote an existential $\Lring$-formula defining $[z]=[z']$.
\end{definition}

With $g_Q$ as in Section~\ref{sec:notation}, put
\[
 h_0(T)=\frac{1}{g_Q(T)},\qquad h_1(T)=\frac{T}{g_Q(T)}.
\]

\begin{lemma}\label{as:orbit}
Let $a,b\in K\setminus\kappa$.
Then 
$[h_0(b)]\neq[c]$ for each $c\in \kappa$,
and
$[h_0(a)]=[h_0(b)]\wedge[h_1(a)]=[h_1(b)]$ holds if and only if $a=b^{p^j}$ or $b=a^{p^j}$ for some $j\ge0$. 
\end{lemma}

\begin{proof}
Since $[z^p]=[z]$ and $h_0,h_1\in k(T)$, taking a $p$th power preserves the classes in the statement.
We can thus
assume without loss of generality that
$a,b\notin K^p$. 
For the second claim it then suffices to show that $[h_0(a)]=[h_0(b)]\wedge[h_1(a)]=[h_1(b)]$ implies $a=b$.
We may moreover assume that ${\rm deg}(a)\leq{\rm deg}(b)$.
By Lemma~\ref{pre:simple}, 
there are at least $(Q-4)\deg(b)+4$ geometric points $P$
at which $b$ is unramified with $b(P)\in\F_Q$. 
On the other hand, $a$ is ramified at at most $2\deg(a)-2$ of these points.
At any remaining point $P$, 
$v_P(h_0(b))=-1$, and $v_P(h_0(a))\geq0$ unless $a(P)\in\F_Q$, in which case $v_P(h_0(a))=-1$. 
As $[h_0(a)]=[h_0(b)]$ implies $h_0(a)-h_0(b)=\wp(x)$ for some $x\in K$,
and either $v_P(\wp(x))\geq0$ or $v_P(\wp(x))\equiv 0\pmod p$, this shows that
in fact $a(P)\in\F_Q$, $v_P(h_0(a))=-1$, 
and $\frac{h_0(b)}{h_0(a)}(P)=1$.
As $[h_1(a)]=[h_1(b)]$ implies $ah_0(a)-bh_0(b)=\wp(y)$ for some $y\in K$,
this shows that
$(a-b)(P)=\frac{\wp(y)}{h_0(a)}(P)=0$.
Thus $a=b$, since otherwise
\[
   {\rm deg}(a-b)_0 \geq (Q-4)\deg(b)+4-(2\deg(a)-2) \geq
   (Q-6)\deg(b)
   > \deg(a)+\deg(b) \geq {\rm deg}(a-b)_\infty.
\]
Finally, if $[h_0(b)]=[c]$, applying the above (with $a=b$),
for any $P$ as above we get 
$v_P(h_0(b))=-1$ and $v_P(h_0(b)-c)=v_P(\wp(x))$ for some $x\in K$,
which for $c\in\kappa$ is a contradiction.
\end{proof}

\begin{definition}\label{def:coefficient-code}
Fix a normal basis generator $\beta$ of $\kappa$,
with minimal polynomial $g_\beta\in k[S]$ of degree $m=[\kappa:k]$.
We define the code of $f\in\kappa[T]$ (with respect to $\beta$) as $\ulcorner f\urcorner_{\beta} := (\ulcorner g_\beta\urcorner,\ulcorner f_\beta\urcorner)\in\mathbb{N}^2$,
where 
$f=\sum_{j=0}^{m-1}\beta^j f_j(T)$ with $f_0,\dots,f_{m-1}\in k[T]$ and
$f_\beta:=\sum_{j=0}^{m-1}T^jf_j(T^m)\in k[T]$.
Let $\mathcal{C}\subseteq\mathbb{N}^2$ be the set of all such codes, where $\kappa$, $\beta$ and $f$ vary.
\end{definition}

\begin{lemma}\label{lem:coefficient-decoding}
The set of codes $\mathcal{C}$ is decidable
and the map $D\colon\mathcal{C}\rightarrow k[S]\times k[T,S]$,
$\ulcorner f\urcorner_\beta\mapsto(g_\beta,F)$ 
where ${\rm deg}_S(F)<{\rm deg}(g_\beta)$
and $f=F(T,\beta)$,
is computable.
\end{lemma}

\begin{proof}
Given $\ulcorner f\urcorner_\beta$,
we argue that
$D(\ulcorner f\urcorner_\beta)=(g_\beta,F)$
can be computed:
First read off $g_\beta$ and $f_\beta$ from the base-$p$ digits of its two entries.
Let $m=\deg(g_\beta)$. 
Grouping the terms of $f_\beta$ by exponent modulo $m$ gives
$f_\beta(T)=\sum_{j=0}^{m-1}T^jf_j(T^m)$
with uniquely determined $f_0,\dots,f_{m-1}\in k[T]$,
and we compute
$F(T,S):=\sum_{j=0}^{m-1}S^jf_j(T)$.
Note that $F$ is uniquely determined,
as $1,\beta,\ldots,\beta^{m-1}$ is a basis of $\kappa/k$.

To decide for $\mathbf{e}=(e_1,e_2)\in\mathbb{N}^2$
whether $\mathbf{e}\in \mathcal C$, 
test whether $e_1=\ulcorner g\urcorner$
for a monic irreducible $g\in k[S]$ of degree $m\geq1$.
If so, put $\kappa:=k[S]/(g)$ and $\beta:=S\bmod g$, and test by linear algebra over $k$ whether $\beta,\beta^p,\ldots,\beta^{p^{m-1}}$ form a basis of $\kappa/k$.
If yes, then $\mathbf{e}\in\mathcal{C}$, as every $e_2$ is the code of some $f_\beta$.
\end{proof}

\begin{lemma}\label{as:coefficients}
Let $r_1,\dots,r_s\in k(T,Y)$. 
There is an existential $\Lring$-formula $S_u^{\Phi,r_1,\dots,r_s}$
such that for each $\kappa$, each $u\in K\setminus\kappa$ and all $z_1,\dots,z_s\in K$,
$S_u^{\Phi,r_1,\dots,r_s}(z_1,\dots,z_s)$ holds in $K$ if and only if
there is $f\in\kappa[T]$ such that
for each $i=1,\dots,s$,
$r_i(T,f(T))$ is defined and $[z_i]=[r_i(u,f(u))]$.
If $u\in\kappa$ and $S_u^{\Phi,r_1,\dots,r_s}(z_1,\dots,z_s)$ holds, then each $[z_i]$ is the class of an element of $\kappa$.
\end{lemma}

\begin{proof}
Given a pair $\mathbf e\in\mathbb N^2$, use Lemma~\ref{lem:coefficient-decoding} to test $\mathbf e\in\mathcal C$ and, if so, compute $(g,F)=D(\mathbf e)$.
Then $\beta=S\bmod g$ is a normal basis generator of $L=k[S]/(g)$ over $k$ with minimal polynomial $g=g_\beta$ of degree $m$.
The decoded polynomial is $F(T,\beta)\in L[T]$.
As $\beta,\beta^{p^{-1}},\dots,\beta^{p^{-m+1}}$ is also a basis of $L/k$,
we can write any $w\in L(T)$ 
as $w=\sum_{j=0}^{m-1}\beta^{p^{-j}}\tilde{w}_j(T)$ with $\tilde{w}_j\in k(T)$
and define 
$R_\beta(w):=\sum_{j=0}^{m-1}\tilde{w}_j(T)^{p^j}\in k(T)$.
Each summand of $w$ lies in the same Artin--Schreier class as its $p^j$th power, namely $\beta \tilde{w}_j(T)^{p^j}$, hence
\begin{equation}\label{as:normal-basis}
                       w-\beta R_\beta(w)\in\wp(L(T)).
\end{equation}
If $w\in L[T]$, we get $\tilde{w}_j\in k[T]$, and thus $w-\beta R_\beta(w)\in\wp(L[T])$.

If $w_i:=r_i(T,F(T,\beta))\in L(T)$ is defined for every $i$, let
\[
 G:=g_\beta(g_Q(T)),\;  
 w_*:=\frac{G}{g_Q(T)-\beta},\;
 H:=R_\beta(w_*),\; 
 \frac{N_i}{D_i}:=R_\beta(w_i).
\]
We have that $G\in k[T]$;
since $g_\beta(\beta)=0$, we get that
$g_Q(T)-\beta$ divides $G$, thus $w_*\in L[T]$
and $H\in k[T]$;
finally, $R_\beta(w_i)\in k(T)$,
and so we can choose
$N_i, D_i\in k[T]$ coprime with $D_i$ monic.
The coordinates of $w_*$ and $w_i$ with respect to $\beta,\dots,\beta^{p^{-m+1}}$ are computable by linear algebra over $k(T)$,
hence 
the relation between $\mathbf e$ and the codes of $G,H,N_i,D_i$ 
is computable,
and thus
has a positive-existential $\Lp$-definition $\Theta^{r_1,\dots,r_s}$ by Proposition~\ref{prop:DPRM_Lp}.
Write $\Theta_u^\Phi$ for the translation of $\Theta^{r_1,\dots,r_s}$ as in Definition~\ref{def:translation}, with field variables $\mathbf c=(c_0,c_1,c_G,c_H,(c_{N_i},c_{D_i})_{i=1}^s)$.
Take $S_u^{\Phi,r_1,\dots,r_s}(z_1,\dots,z_s)$ to be the formula
\[
\begin{aligned}
 \exists\mathbf c,s_0,h,(n_i,d_i)_{i=1}^s,b\,\Bigl(
 &\Theta_u^\Phi(\mathbf c)
 \wedge \mathsf{Eval}_u^\Phi(c_G,s_0)\wedge\mathsf{Eval}_u^\Phi(c_H,h)\\
 &{}\wedge\mathsf C_p(b)\wedge g_Q(u)\ne b
 \wedge\mathsf{AS}_p\bigl(s_0/(g_Q(u)-b),bh\bigr)\\
 &{}\wedge\bigwedge_{i=1}^s\bigl(
 \mathsf{Eval}_u^\Phi(c_{N_i},n_i)\wedge\mathsf{Eval}_u^\Phi(c_{D_i},d_i)
 \wedge d_i\ne0\wedge\mathsf{AS}_p(z_i,bn_i/d_i)\bigr)\Bigr).
\end{aligned}
\]
If $u\in\kappa$ and the formula holds, 
$\mathsf{Eval}_u^\Phi(c_{N_i},n_i)\wedge\mathsf{Eval}_u^\Phi(c_{D_i},d_i)$ implies
$n_i,d_i\in\kappa$ for all $i$,
by Proposition~\ref{pack:ring}.
Since $\mathsf C_p(b)$ holds and $d_i\ne0$, 
$\mathsf{AS}_p(z_i,bn_i/d_i)$ implies that $[z_i]=[bn_i/d_i]$ with $bn_i/d_i\in\kappa$, as claimed.

Now let $\kappa$, $u\in K\setminus\kappa$
and $z_1,\dots,z_s\in K$ with
$S_u^{\Phi,r_1,\dots,r_s}(z_1,\dots,z_s)$ be given.
Fix $\xi$ as in Definition~\ref{def:eta} and put $\mathbf e=(\overline{c_0},\overline{c_1})$.
By Proposition~\ref{arith:translation}(a), $\mathbf e\in\mathcal C$ and the remaining entries of $\mathbf c$, read at the same $\xi$, encode the polynomials computed above from $D(\mathbf e)$.
By Proposition~\ref{pack:ring}(a), $s_0=G(u)$, $h=H(u)$, $n_i=N_i(u)$ and $d_i=D_i(u)$.
To see that $g_\beta(b)=0$, use $\mathsf{AS}_p(s_0/(g_Q(u)-b),bh)$ to obtain $y\in K$ with
\begin{equation}\label{eq:ypyg}
 y^p-y=\frac{g_\beta(g_Q(u))}{g_Q(u)-b}-bH(u) \in K_u=K^{p^{\delta(u)}}.
\end{equation}
The equation is separable in $y$, and $K/K_u$ is purely inseparable, so $y\in K_u$. 
In $K_u$ the map $u$ is separating, so Lemma~\ref{pre:simple} gives a geometric point $P$
at which $u$ is unramified and $g_Q(u(P))=b$.
Then $v_P(bH(u))\geq0$ and $v_P(g_Q(u)-b)=1$. 
If $g_\beta(b)\ne0$, 
then $v_P(g_\beta(g_Q(u)))=0$, so
the right-hand side of \eqref{eq:ypyg} has a simple pole at $P$, whereas every pole of $y^p-y$ has order divisible by $p$.
Thus $g_\beta(b)=0$,
so we get an embedding $\iota\colon L\rightarrow\kappa$ with $\iota(\beta)=b$,
which extends to $\iota\colon L(T)\rightarrow K$
by setting $\iota(T)=u$.
Put $f:=F(T,b)\in\kappa[T]$.
As $\iota(w_i)=\iota(r_i(T,F(T,\beta)))=r_i(u,f(u))$,
\eqref{as:normal-basis} for $w_i$ gives
$[r_i(u,f(u))]=[bN_i(u)/D_i(u)]$,
which combined with
$\mathsf{AS}_p(z_i,bn_i/d_i)$
shows that
$[z_i]=[r_i(u,f(u))]$, as claimed.

Conversely, 
suppose we are given
$\kappa$, $u\in K\setminus\kappa$, $f\in\kappa[T]$ and $z_1,\dots,z_s\in K$ such that each $r_i(T,f(T))$ is defined
and $[r_i(u,f(u))]=[z_i]$.
Choose a normal basis generator $b$ of $\kappa/k$.
Lemma~\ref{lem:coefficient-decoding} gives $D(\ulcorner f\urcorner_b)=(g_b,F)$ with $F(T,b)=f$.
Take $c_0:=\underline{\ulcorner g_b\urcorner}$, $c_1:=\underline{\ulcorner f_b\urcorner}$ and $c_G:=\underline{\ulcorner G\urcorner}$, etc.
Proposition~\ref{arith:translation}(b) gives $\Theta_u^\Phi(\mathbf c)$,  
and Proposition~\ref{pack:ring}(b)
gives
$\mathsf{Eval}_u^\Phi(c_G,G(u))$ etc.,
so we can choose $s_0:=G(u)$ etc.
Under the embedding 
$\iota\colon L(T)\rightarrow K$ given by
$\iota(\beta)=b$ and $\iota(T)=u$,
equation~\eqref{as:normal-basis} for $w_*$ and $w_i$ gives
$[G(u)/(g_Q(u)-b)]=[bH(u)]$ and $[r_i(u,f(u))]=[bN_i(u)/D_i(u)]$,
thus
$\mathsf{AS}_p(s_0/(g_Q(u)-b),bh)$
and 
$\mathsf{AS}_p(z_i,bn_i/d_i)$
hold.
Note that all denominators are nonzero since $u$ is transcendental over $\kappa$.
We conclude that 
$S_u^{\Phi,r_1,\dots,r_s}(z_1,\dots,z_s)$
holds in $K$.
\end{proof}

\begin{proposition}\label{pole:reduction}
Let $\Phi$ be an existentially $\Lring$-definable
$\ell$-pole predicate. 
There is an existential $\Lring$-formula $\phi_p(x,u)$ that defines $\kappa[u]$ in $\kappa(t)$ for every $u$ and every $\kappa$.
\end{proposition}

\begin{proof}
Put $m=p+1$. For $i=0,1$ let
$r_i(T,Y):=h_i(Y^m+h_0(T))$.
With $S_u^\Phi:=S_u^{\Phi,r_0,r_1}$ from Lemma~\ref{as:coefficients}, define
$\phi_p(x,u)$ as
$$
\mathsf C_p(x)\ \lor \exists y,v\,\bigl(g_Q(u)y=1\ \wedge\ v=x^m+y
 \wedge\ S_u^\Phi(h_0(v),h_1(v))\bigr).
$$
Here $S_u^\Phi(h_0(v),h_1(v))$ abbreviates the existential $\Lring$-formula
\[
\exists z_0,z_1\,\bigl(g_Q(v)z_0=1\ \wedge\ g_Q(v)z_1=v\ \wedge\ S_u^\Phi(z_0,z_1)\bigr).
\]
First suppose that $u\in\kappa$.
Then $\mathsf{C}_p(x)$ holds precisely for $x\in\kappa[u]=\kappa$,
so we only need to verify that 
if the second disjunct is satisfied with witnesses $y,v$, then $x\in\kappa$.
First, $g_Q(u)y=1$ implies that $g_Q(u)\neq0$ and $y\in\kappa$.
By Lemma~\ref{as:coefficients}, $[h_0(v)]$ is the class of a constant,
hence
$v\in\kappa$ by Lemma~\ref{as:orbit},
which since $v=x^m+y$ implies that $x\in\kappa$.

Suppose now that $u\notin\kappa$, 
write $u=u_0^{p^d}$ with $d=\delta(u)$.
By Lemma~\ref{pre:simple}
there is a geometric point $P$
at which $u_0$ is unramified with $u_0(P)\in\F_Q$.
Set $y:=h_0(u)$.
Then $v_P(u)\geq 0$ and $v_P(y)=-p^d$. 
For every $f\in\kappa[T]$, 
$v_P(f(u)^m+y)=v_P(y)<0$,
and also $v_P(x^m+y)<0$, 
as $v_P(x^m)=mv_P(x)\neq -p^d= v_P(y)$.

If $x=f(u)$ for some $f\in\kappa[T]$,
the second disjunct of $\phi_p(x,u)$ holds
with $y:=h_0(u)$ and $v:=x^m+y$. 
Indeed, the pole of $v$ ensures that the substitutions are defined, and
$[r_i(u,f(u))]=[h_i(f(u)^m+h_0(u))]=[h_i(v)]$
for $i=0,1$,
so $S_u^\Phi(h_0(v),h_1(v))$
holds by
Lemma~\ref{as:coefficients}.

Conversely, if the second disjunct holds, Lemma~\ref{as:coefficients} gives $f\in\kappa[T]$ such that, for $i=0,1$,
$[h_i(v)]=[r_i(u,f(u))]=[h_i(w)]$, 
where $v:=x^m+y$, $w:=f(u)^m+y$, $y:=h_0(u)$. 
By Lemma~\ref{as:orbit},
$v=w^{p^j}$ or $w=v^{p^j}$ for some $j\geq0$.
If $v=w^{p^j}$ with $j>0$, then
$x^m=f(u)^{mp^j}+y^{p^j}-y$,
leading to the contradiction
$mv_P(x)=v_P(f(u)^{mp^j}+y^{p^j}-y)=-p^{d+j}$, since $m=p+1$ does not divide $p^{d+j}$.
And if $w=v^{p^j}$ with $j>0$,
then $x^{mp^j}=f(u)^m+y-y^{p^j}$,
leading to the contradiction
$mp^jv_P(x)=v_P(f(u)^m+y-y^{p^j})=-p^{d+j}$.
Thus $v=w$,
hence $x^m=f(u)^m$, so $x=0$ or $x/f(u)\in\kappa$. 
In either case $x\in\kappa[u]$.
\end{proof}

\pdfbookmark[0]{References}{bibliography}

\end{document}